\documentclass[a4paper]{amsart}
\usepackage{fix-cm}
\usepackage[final]{microtype}
\usepackage[dvipsnames,svgnames,x11names,hyperref]{xcolor}
\usepackage{dsfont,url,graphicx,verbatim,amssymb,enumerate,stmaryrd,booktabs,lmodern,mathtools,mathabx,nicefrac}
\SetSymbolFont{stmry}{bold}{U}{stmry}{m}{n}
\usepackage[pagebackref,colorlinks,citecolor=Mahogany,linkcolor=Mahogany,urlcolor=Mahogany,filecolor=Mahogany]{hyperref}
\usepackage[capitalize]{cleveref}
\usepackage[mathscr]{euscript}
\usepackage[margin=1.33in]{geometry}
\usepackage{tikz,tikz-cd}
\usetikzlibrary{matrix,calc,positioning,arrows,decorations.pathreplacing,patterns,arrows,patterns.meta}
\tikzset{
  snake left/.style={
    rounded corners,
    to path={
      let \p1 = (\tikztostart.east),
          \p2 = (\tikztotarget.west),
          \p3 = ($(\p1)!0.5!(\p2)$),
          \n1 = {8pt} 
      in
      (\p1)
      -- (\x1 + \n1, \y1)
      -- (\x1 + \n1, \y3)
      -- (\x2 - \n1, \y3) \tikztonodes
      -- (\x2 - \n1, \y2)
      -- (\p2)
    }
  }
}

\newtheorem{theorem}{Theorem}[section]
\newtheorem*{theorem*}{Theorem}
\newtheorem{lemma}[theorem]{Lemma}
\newtheorem{proposition}[theorem]{Proposition}
\newtheorem{corollary}[theorem]{Corollary}
\newtheorem*{corollary*}{Corollary}

\newtheorem{atheorem}{Theorem}

\newtheorem{innercustomgeneric}{\customgenericname}
\providecommand{\customgenericname}{}
\newcommand{\newcustomtheorem}[2]{%
  \newenvironment{#1}[1]
  {%
   \ifdefined\crefalias\crefalias{innercustomgeneric}{#2}\fi
   \renewcommand\customgenericname{#2}%
   \renewcommand\theinnercustomgeneric{##1}%
   \innercustomgeneric
  }
  {\endinnercustomgeneric}%
  \ifdefined\crefname\crefname{#2}{#2}{#2s}\fi
}
\newcustomtheorem{customthm}{Theorem}

\newcustomtheorem{customconj}{Conjecture}
\theoremstyle{definition}
\newtheorem{definition}[theorem]{Definition}
\newtheorem*{definition*}{Definition}

\theoremstyle{remark}

\newtheorem*{example*}{Example}
\newtheorem*{remark*}{Remark}

\newtheorem{remark}[theorem]{Remark}

\renewcommand{\sf}[1]{{\mathsf{#1}}}
\newcommand{\scr}[1]{{\mathscr{#1}}}
\renewcommand{\rm}[1]{{\mathrm{#1}}}

\newcommand{\ol}[1]{{\overline{#1}}}
\newcommand{\ds}[1]{{\mathds{#1}}}
\newcommand{\fr}[1]{{\mathfrak{#1}}}
\newcommand{\bb}[1]{{\mathds{#1}}}

\renewcommand{\bf}[1]{{\mathbf{#1}}}
\newcommand{\lra}{\longrightarrow}

\newcommand{\op}{\rm{op}}

\makeatletter
\newcommand{\superimpose}[2]{{%
  \ooalign{%
    \hfil$\m@th#1\@firstoftwo#2$\hfil\cr
    \hfil$\m@th#1\@secondoftwo#2$\hfil\cr
  }%
}}
\makeatother

\newcommand{\Fun}{\rm{Fun}}

\newcommand{\aug}{\rm{aug}}

\newcommand{\Ch}{{\scr{C}\rm{h}}}

\newcommand{\PGL}{\rm{PGL}}
\newcommand{\GL}{\rm{GL}}

\newcommand{\Spc}{{\scr{S}\rm{pc}}}

\newcommand{\alg}{\rm{alg}}
\newcommand{\Alg}{\rm{Alg}}

\newcommand{\coAlg}{\rm{coAlg}}
\newcommand{\Q}{\ds{Q}}
\newcommand{\N}{\ds{N}}
\newcommand{\Z}{\ds{Z}}
\newcommand{\C}{\ds{C}}
\newcommand{\R}{\ds{R}}

\renewcommand{\cot}{\rm{cot}}
\newcommand{\triv}{\rm{triv}}
\newcommand{\prim}{\rm{prim}}

\newcommand{\free}{\rm{free}}

\newcommand{\fil}{\rm{fil}}
\newcommand{\gc}{\rm{gc}}

\newcommand{\indec}{\rm{indec}}

\newcommand{\gr}{\rm{gr}}
\newcommand{\Fin}{\rm{Fin}}
\newcommand{\coLie}{\rm{\rm{coLie}}}

\newcommand{\SL}{\rm{SL}}
\newcommand{\BGL}{\rm{BGL}}

\newcommand{\BGLb}{\bf{BGL}}

\newcommand{\pr}{\rm{pr}}

\newcommand{\StL}{\rm{St}^{\infty}}

\newcommand{\compactcdots}{\mathinner{\cdotp\mkern-2mu\cdotp\mkern-2mu\cdotp}}

\newcommand{\mahoganydashed}[1]{\smash{\textcolor{Mahogany}{\protect\begin{tikz}[baseline=(a.base)] \protect\node[rectangle,draw,dashed] (a) at (0,0) {#1};\end{tikz}}}}

\newcommand{\red}{\rm{red}}
\newcommand{\DQ}{{\scr{D}_\bb{Q}}}

\DeclareMathSymbol{\shortminus}{\mathbin}{AMSa}{"39}

\DeclareFontFamily{U}{min}{}
\DeclareFontShape{U}{min}{m}{n}{<-> udmj30}{}

\AtBeginDocument{%
	\def\MR#1{}
}

\newcommand{\BGMb}{\rm{\bf{BGM}}}

\usepackage{float}
\usepackage{bm}

\title{The stable rank conjecture of Rognes is false}

\author{Alexander Kupers}
\address{Department of Computer and Mathematical Sciences, University of Toronto Scarborough, 1265 Military Trail, Toronto, ON M1C 1A4, Canada}
\email{a.kupers@utoronto.ca}

\author{Ismael Sierra}
\address{School of Mathematics and Statistics, University of Glasgow, University Place, Glasgow, G12 8QQ, United Kingdom.}
\email{ismael.sierradelrio@glasgow.ac.uk}

\date{\today}

\begin{document}
	
\begin{abstract}We give a counterexample to the stable rank conjecture of Rognes, which asserts that for a field and working rationally, his stable rank spectral sequence and the motivic spectral sequence are isomorphic from the $E^2$-page onwards.
\end{abstract}
	
\maketitle

\vspace{-.5cm}

\section{Introduction}

Let $R$ be a ring and let $K(R)$ denote its algebraic $K$-theory spectrum. In \cite{Rognes}, Rognes introduced a \emph{stable rank filtration} on $K(R)$ and analysed the corresponding spectral sequence. Later, in \cite[Conjecture 5.3.1]{RognesMotivic}, Rognes proposed the \emph{stable rank conjecture} for $R$ given by a field $F$: it says that the second page of the rational rank spectral sequence is isomorphic to that of the rational motivic spectral sequence. This would imply that the former collapses rationally at the second page, because the latter does. Recall that for a number field $F$, $r_2$ denotes the number of conjugacy classes of nonreal complex embeddings.

\begin{atheorem} \label{thm: disprove Rognes}
    Suppose $F$ is a number field with $r_2 \ge 2$.
    \begin{enumerate}[(a)]
    \item \label{enum:main-a} The $E^2$-page of rational rank spectral sequence is nonzero in total degree $6$ while the $E^2$-page of the rational motivic spectral sequence must be zero in total degree $6$.
    \item \label{enum:main-b} There is a nonzero $d^2$-differential in the rational rank spectral sequence while the rational motivic spectral sequence has no nonzero $d^2$-differentials.
    \end{enumerate}
\end{atheorem}

The proof of \cref{thm: disprove Rognes} combines three main ingredients. Firstly, we use an alternative construction of the rank spectral sequence that allows us to understand its first differential. This is based on the approach of \cite[Section 13.8]{GKRW18}, also used in \cite[Section 9.2]{KRS1} and \cite[Section 2]{KRS2}. We will review this construction in \cref{sec: rank SS} and prove that this spectral sequence is indeed isomorphic to Rognes' original one for infinite fields in \cref{app:rank-ss-comparison}. Secondly, we use the \emph{canonical multiplicative spectral sequence} introduced in \cite[Theorem 10.20]{GKRW18}, which informally comes from the (negative) filtration of an augmented $E_\infty^\rm{u}$-algebra by powers of its augmentation ideal. As we will see in \cref{lem: rank SS} and \cref{lem:can-mult-ss} the differentials of the rank spectral sequence and the canonical multiplicative spectral sequence are related, allowing us to transfer information between them. Finally, we use as input the computations of \cite{borelyang} on the rational homology of $\GL_n(F)$ for $F$ a number field, which are in turn based on work in analysis and automorphic forms. Their computations allow us to constrain the entries of $E^1$-pages of both spectral sequences, see \cref{sec: number fields second column}. 

\subsection*{Use of AI} AI tools were used only for proofreading. 

\subsection*{Acknowledgments} We want to give special acknowledgement to Daniil Rudenko, as this project was inspired by one in joint collaboration with him. AK acknowledges the support of the Natural Sciences and Engineering Research Council of Canada (NSERC) [funding reference number 512156 and 512250]. 
IS acknowledges the University of Toronto, and was partially supported by a Leverhulme Trust Research Project Grant (RPG-2025-092). 

\tableofcontents

\section{Two spectral sequences} In this section we will review the canonical multiplicative spectral sequence of \cite[Theorem 10.20]{GKRW18} and the rank spectral sequence of \cite[Remark 13.30]{GKRW18}, both in the setup of \cite[Section 9.4]{KRS1}. We will work with $\infty$-categories unless mentioned otherwise.

\subsection{The canonical multiplicative spectral sequence} \label{sec: can mult SS} 

\subsubsection{Setup} We follow the notation of \cite{KRS1} but recall some of it for the benefit of the reader. Category will mean $\infty$-category unless stated otherwise. Let $\Fun(\N,\DQ)$ be the category of functors from the discrete category $\N$ of non-negative integers into the derived category $\DQ$ of the rational numbers. We endow this with the Day convolution symmetric monoidal structure, using addition on the domain and tensor product on the target.

\smallskip

Let $E_\infty^\rm{nu}$ denote the nonunital $E_\infty$-operad, which rationally is equivalent to the nonunital commutative operad $\rm{Com}^\rm{nu}$ and has the shifted Lie cooperad $s\,\coLie$ as its Koszul dual. We say that a nonunital $E_\infty^\rm{nu}$-algebra or shifted Lie coalgebra in $\Fun(\N,\DQ)$ is reduced if the value of its underlying object at $0 \in \N$ is trivial. There is an adjunction
\[\begin{tikzcd} \Alg^\red_{E_\infty^\rm{nu}}(\Fun(\N,\DQ)) \rar[shift left=.5ex]{\cot_{E_\infty^\rm{nu}}} &[20pt] \Fun(\N,\DQ) \lar[shift left=.5ex]{\triv_{E_\infty^\rm{nu}}}\end{tikzcd}\] 
where the right adjoint $\triv_{E_\infty^\rm{nu}}$ makes $X \in \Fun(\N,\DQ)$ into an $E_\infty^\rm{nu}$-algebra with trivial multiplication. Koszul duality says these functors lift to an adjoint equivalence of categories
\[\begin{tikzcd} \Alg^\red_{E_\infty^\rm{nu}}(\Fun(\N,\DQ)) \rar[shift left=.5ex]{\indec_{E_\infty^\rm{nu}}} &[20pt] \coAlg^\red_{s\,\coLie}(\Fun(\N,\DQ)) \lar[shift left=.5ex]{\prim_{s\,\coLie}}.\end{tikzcd}\] 
In particular, if $\bf{R}$ is reduced then the unit natural transformation
\[\bf{R} \overset{\simeq}\lra \prim_{s\,\coLie} (\indec_{E_\infty^\rm{nu}}(\bf{R}))\]
is an equivalence, and thus we may assume that $\bf{R}$ is of the form $\prim_{s\,\coLie}(\bf{L})$ for $\bf{L} \in \Alg_{s\,\coLie}^\red(\Fun(\bb{N},\DQ))$. 

\smallskip

We shall define the $E_\infty$-homology groups of $\bf{R} \in \Alg_{E_\infty^\rm{nu}}(\Fun(\N,\DQ))$ as
\[H^{E_\infty}_{n,d}(\bf{R}) \coloneq \pi_d\big(\indec_{E_\infty^\rm{nu}}(\bf{R})(n)\big).\]
These assemble to a shifted Lie coalgebra $H^{E_\infty}_{*,*}(\bf{R})$, and if $\bf{R} \simeq \prim_{s\,\coLie}(\bf{L})$ then the counit induces an isomorphism  of shifted Lie coalgebras
\begin{equation}\label{eqn:einfty-homology-l} H^{E_\infty}_{n,d}(\bf{R}) \overset{\cong}\lra H_{n,d}(\bf{L}).\end{equation}

\subsubsection{The canonical multiplicative spectral sequence} The canonical multiplicative spectral sequence was defined in \cite{GKRW18} in terms of a certain left adjoint $\smash{(-1)_!^\alg}$, but for our purposes it is convenient to give more explicit description. We will not justify these descriptions agree, since we will not need this. 

We start with the rectification results described in \cite[Appendix B.4]{KRS1}, describing certain subcategories of (co)algebras as localisations of 1-categories. More precisely,
\begin{align*}\Alg^\red_\rm{Com}(\Fun(\bb{N},\rm{Ch}_\bb{Q}))[W^{-1}] &\overset{\simeq}\lra \Alg^\red_{E_\infty^\rm{nu}}(\Fun(\bb{N},\DQ)),\\
\coAlg^\red_{s\,\coLie}(\Fun(\bb{N},\rm{Ch}_\bb{Q}))[W^{-1}] &\overset{\simeq}\lra \coAlg^\red_{s\,\coLie}(\Fun(\bb{N},\DQ)),\end{align*} where $W$ is the class of maps that are weak equivalences on underlying objects (the reference above had a connectivity condition but it suffices our (co)algebras are reduced). Under these equivalences, $\prim_{s\,\coLie}$ is given by the cobar construction $\Omega^{s\,\coLie} \coloneq \Sigma^{-1} \circ \Omega^\rm{coLie} \circ \Sigma$ \cite[Definition C.14]{KRS1}. It has the explicit formula
\[\Omega^{s\, \coLie}(\bf{L}) \coloneq (\rm{Com}^\rm{nu} \bf{L},d_\bf{L}+d_\Omega)\]
where $d_\bf{L}$ is the unique graded derivation induced by the differential $d \colon \bf{L} \to \Sigma \bf{L}$ of $\bf{L}$, and $d_\Omega$ is the unique graded derivation induced by the shifted cobracket 
\[\Sigma\bf{L} \xrightarrow{\Sigma \delta} \coLie(2) \otimes_{\fr{S}_2}(\Sigma\bf{L})^{\otimes_2} \cong \Sigma^2 S^2 \bf{L},\]
where the last isomorphism uses that the suspension introduces an extra Koszul sign, and $S^2$ denotes $\rm{Com}(2) \otimes_{\fr{S}_2} (-)^{\otimes 2}$ in $\Fun(\N,\Ch_\Q)$. 

In this model, the \emph{canonical multiplicative filtration} arises from the filtration 
\[\rm{fil}^\rm{can}_p \Omega^\rm{s \, \coLie}(\bf{L}) \coloneq ( \rm{Com}^\rm{nu}_{\ge -p}(\bf{L}), d_{\bf{L}}+d_\Omega) \quad \text{with} \quad \rm{Com}^\rm{nu}_{\ge -p}(\bf{L}) \coloneq \bigoplus_{k \ge -p} \rm{Com}^\rm{nu}(k) \otimes_{\fr{S}_k} \bf{L}^{\otimes k}.\]
Note that this is interesting in \emph{negative} filtration, as $\rm{fil}^\rm{can}_p \Omega^\rm{s \, \coLie}(\bf{L}) = \Omega^\rm{s \, \coLie}(\bf{L})$ for $p \geq -1$. The differential preserves this filtration as 
\[d_\bf{L}\big( \rm{fil}^\rm{can}_p \Omega^\rm{s \, \coLie}(\bf{L})\big) \subseteq \rm{fil}^\rm{can}_{p} \Omega^\rm{s \, \coLie}(\bf{L}) \quad \text{and} \quad d_\Omega \big( \rm{fil}^\rm{can}_p \Omega^\rm{s \, \coLie}(\bf{L})\big) \subseteq \rm{fil}^\rm{can}_{p-1} \Omega^\rm{s \, \coLie}(\bf{L}).\] 
Its associated graded is given by 
\[\gr^\rm{can}_p \Omega^{s \, \coLie}(\bf{L}) \cong \rm{Com}^\rm{nu}(-p) \otimes_{\fr{S}_{-p}} \bf{L}^p \eqcolon S^{-p} \bf{L}.\]
The following summarises the properties of the associated spectral sequence. We follow the \emph{rank spectral sequence indexing convention} of \cite[Notation 2.20]{KRS2}. Here $n$ represents the rank (in other words, the $\N$-grading in $\Fun(\N,\Ch_\Q)$) and there is actually a separate spectral sequence for each $n$), $p$ is the filtration degree, and $d$ is the total homological degree. 

\begin{lemma} \label{lem:can-mult-ss}
    There is a strongly convergent spectral sequence 
    \[\scr{E}^1_{n,p,d} = (S^{-p} H_{*,*}^{E_\infty}(\bf{R}))_{n,d}\Longrightarrow H_{n,d}(\bf{R})\]
    whose differentials $D^r$ have tridegree $(0,-r,-1)$ (i.e.~given by $D^r \colon \scr{E}^r_{n,p,d} \to \scr{E}^r_{n,p-r,d-1}$) and which satisfies:
    \begin{enumerate}[\noindent (i)]
    \item It is a multiplicative spectral sequence, with product on the $E^1$-page induced by the product on the free graded-commutative algebra and converging to the product of $\bf{R}$ on the abutment.
     \item \label{enum:can-mult-ss-i} We have $\scr{E}^1_{n,p,d}=0$ for $p \ge 0$ and $D^r$ vanishes on $\smash{\scr{E}^r_{n,p,d}}$ for $r>n+p$.
    \item \label{enum:can-mult-ss-ii} There is a commutative square \[\begin{tikzcd}\scr{E}^1_{n,-1,d}= H^{E_\infty}_{n,d}(\bf{R}) \dar{\cong} \rar{D^1} & \scr{E}^1_{n,-2,d-1}= (S^2 H_{*,*}^{E_\infty}(\bf{R}))_{n,d-1} \dar{\cong} \\
        H_{n,d}(\bf{L}) \rar{\delta} & H_{n,d}(\Sigma S^2 \bf{L})\end{tikzcd}\]
   where the bottom horizontal map is the shifted cobracket in the homology of $\bf{L}$ and the vertical isomorphisms are as in \eqref{eqn:einfty-homology-l},
    \item \label{enum:can-mult-ss-iii} The edge homomorphism $H_{n,d}(\bf{R}) \to \scr{E}^1_{n,-1,d}= H_{n,d}^{E_\infty}(\bf{R})$ is the canonical map from homology to $E_\infty$-homology. 
    \end{enumerate}
\end{lemma}

\begin{proof}
The formula for the $\scr{E}^1$ page follows from the above description of the associated graded, using that $d_\Omega$ strictly decreases filtration degree so $\gr(d_\bf{L}+d_\Omega)=d_\bf{L}$, the K\"unneth theorem, and the isomorphism $H_{n,d}(\bf{L}) \cong H_{n,d}^{E_\infty}(\bf{R})$ of \eqref{eqn:einfty-homology-l}. The entries of $\scr{E}^1$ vanish in filtration degrees $p \ge 0$ by construction, so the spectral sequence is a half-plane spectral sequence with entering differentials in the sense of Boardman \cite{BoardmanSS}. Since the algebra $\bf{R}$ is reduced, $\scr{E}^1_{n,p,d}=0$ for $p<-n$ and hence $D^r$ vanishes on $\scr{E}^r_{n,p,d}$ if $r > p+n$, justifying \eqref{enum:can-mult-ss-i}. By \cite[Theorem 7.1]{BoardmanSS} and the remark after it in loc. cit. then the spectral sequence converges strongly. 

The first differential $D^1$ is induced by $d_\Omega$ on the associated graded, and hence gets identified with the (shifted) cobracket $\delta$ on the homology of $\bf{L}$. This proves \eqref{enum:can-mult-ss-ii}. For \eqref{enum:can-mult-ss-iii}, observe that the edge homomorphism is induced by the canonical map $\Omega^\rm{s \, \coLie}(\bf{L}) \to \bf{L}$ projecting
to the highest filtration part of the associated graded, and under the explicit description of Koszul duality in terms of (co)bar constructions, this agrees with the canonical map from an $E_\infty^\rm{nu}$-algebra to its indecomposables.  
\end{proof}

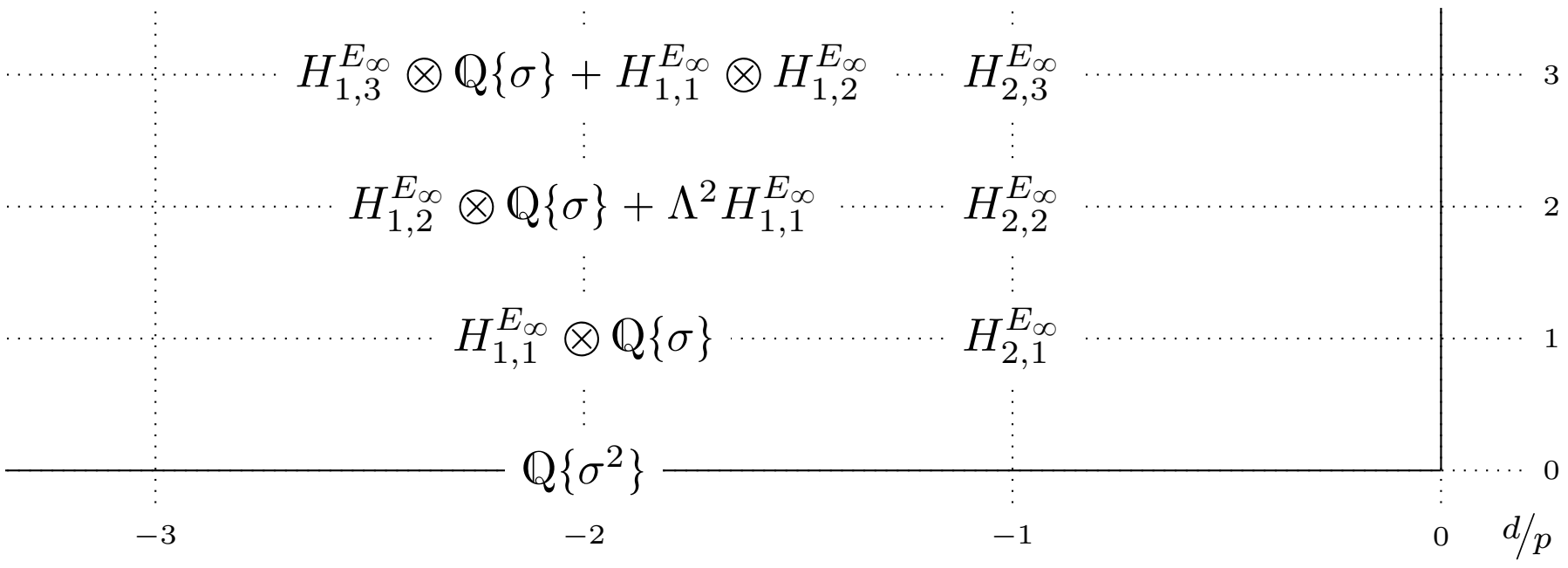
\begin{figure}[H]
	\begin{tikzpicture}[xscale=1.3]
	\begin{scope}
	\clip (-{2.5*3.75+1},-1) rectangle (1,3.5);
	\draw (-12,0)--(0,0);
	\draw (0,0) -- (0,9);
	\foreach \s in {0,...,7}
	{
		\draw [dotted] (-12,\s)--(.5,\s);
		\node [fill=white] at (.5,\s) [right] {\tiny $\s$};
	}
	\foreach \s in {-5,...,0}
	{
		\draw [dotted] ({2.5*\s},-0.5)--({2.5*\s},8.5);
		\node [fill=white] at ({2.5*\s},-.5) {\tiny $\s$};
	}

    \node [fill=white] at (-2.5,1) {$H^{E_\infty}_{2,1}$};
    \node [fill=white] at (-2.5,2) {$H^{E_\infty}_{2,2}$};
    \node [fill=white] at (-2.5,3) {$H^{E_\infty}_{2,3}$};

    \node [fill=white] at (-5,0) {$\Q\{\sigma^2\}$};
   \node [fill=white] at (-5,1) {$H^{E_\infty}_{1,1} \otimes \Q\{\sigma\}$};
   \node [fill=white] at (-5,2) {$H^{E_\infty}_{1,2} \otimes \Q\{\sigma\} + \Lambda^2 H^{E_\infty}_{1,1}$};
   \node [fill=white] at (-5,3) {$H^{E_\infty}_{1,3} \otimes \Q\{\sigma\} + H^{E_\infty}_{1,1} \otimes H^{E_\infty}_{1,2} $};
	
	\node at (.5,-.5) {$\nicefrac{d}{p}$};
	\end{scope}
	\end{tikzpicture}
	\caption{The $E^1$-page $\smash{\scr{E}^1_{2,p,d}}$ of the canonical multiplicative spectral sequence in rank $2$, converging to $H_{2,d}(\bf{R})$. We abbreviate $\smash{H^{E_\infty}_{n,d}} \coloneq \smash{H^{E_\infty}_{n,d}}(\bf{R})$. We assume $\bf{R}$ is reduced and its $E_\infty$-homology vanishes in bidegree $(n,d)$ with $d \leq 0$ except for $(1,0)$ where it is given by $\Q\{\sigma\}$. We write $+$ for $\oplus$ to improve readability. The $d^r$-differential has bidegree $(-r,-1)$.}
	\label{figcan}
\end{figure}

We will use the following property of this spectral sequence:

\begin{lemma} \label{lem: collapse can mult SS for free algebras}
    If $\bf{R}$ is a free $E_\infty^\rm{nu}$-algebra, i.e. $\bf{R} \simeq \free_{E_\infty^\rm{u}}(X)$ for some $X \in \Fun(\DQ,\N)$, then the canonical multiplicative spectral sequence collapses at the first page and multiplication induces an isomorphism
    \[\bigoplus_{k \geq -p} S^{-p} H_{*,*}(X) \overset{\cong}\lra \fil^\rm{can}_p H_{*,*}(\bf{R}).\]
\end{lemma}

\begin{proof}
    By Koszul duality, $\bf{R}$ is a free $E_\infty^\rm{nu}$-algebra on $X$ if and only if $\indec_{E_\infty}(\bf{R})$ is equivalent to a cotrivial shifted Lie coalgebra on $X$. In particular, we may assume $d_\Omega=0$ since $\delta$ vanishes. Thus, $\Omega^{s \, \coLie}(\bf{L})= (\rm{Com}^\rm{nu} (\bf{L}), d_\bf{L})$ and the filtration $\fil_\bullet^\rm{can}$ becomes an extra grading. This implies the collapse and the descriptions for $H_{*,*}(\bf{R})$ and $\fil_\bullet^\rm{can} H_{*,*}(\bf{R})$ in terms of $H_{*,*}^{E_\infty}(\bf{R}) \cong H_{*,*}(X)$.
\end{proof}

\subsection{The rank spectral sequence} \label{sec: rank SS}
In this section we will first review general properties of the rank spectral sequence from the $E_\infty$-algebra perspective of Galatius--Kupers--Randal-Williams \cite{GKRW18, KRS1, KRS2}. In the next section we will specialize to the case of the (rationalisation of the) $E_\infty$-algebra of general linear groups over a field and the result in the appendix allows us to compare it to the construction of Rognes \cite{Rognes}: namely, the rank filtration used below is the rationalisation of the one by iterated bar construction for $\sf{C}$ the category of finite-dimensional vector spaces over $F$. The appendix shows agrees with that on the $N_\bullet$-construction and, since the Nesterenko--Suslin property holds for finite-dimensional vector spaces over an infinite field \cite[Theorem 1.8]{NesterenkoSuslin}, also the $S_\bullet$-construction. The latter was the rank spectral sequence used by Rognes.

\subsubsection{Setup} The input is a $E_\infty^\rm{u}$-algebra $\bf{R}^\rm{u} \in \Alg_{E_\infty^\rm{u}}(\Spc)$ in the category of spaces. We assume its monoid of path components $\pi_0(\bf{R}^\rm{u})$ is isomorphic to the commutative monoid $\bb{N}$ of non-negative integers under addition. We can use this hypothesis to lift this to an object $\bf{R}^\rm{u} \in \Alg_{E_\infty^\rm{u}}(\Fun(\bb{N},\Spc))$, with $\bf{R}^\rm{u}(n)$ the path component of $\bf{R}^\rm{u}$ corresponding to $n \in \bb{N}$. There is a unique map $\epsilon \colon \bf{R}^\rm{u} \to \bf{N}$ in $\Alg_{E_\infty^\rm{u}}(\Fun(\N,\Spc))$, where $\bf{N}$ is $\bb{N}$ considered as an $E_\infty^\rm{u}$-algebra in $\Fun(\bb{N},\Spc)$. Upon taking rational chains, this yields a map in $\Alg_{E_\infty^\rm{u}}(\Fun(\N,\DQ))$
\[\epsilon \colon \bf{R}^\rm{u}_\bb{Q} \lra \bf{N}_\bb{Q} \eqcolon \bb{Q}[t].\]

\subsubsection{The rank spectral sequence} The restriction along the natural inclusion $\iota \colon \bb{N} \to \bb{N}_{\leq}$ of the discrete category of nonnegative integers into the poset of nonnegative integers ordered in the usual manner, induces a functor on $E_\infty^\rm{u}$-algebras. It has a left adjoint $\iota_!^\alg$, which we can apply to the above morphism to get
\[\iota^\alg_! \epsilon \colon \iota_!^\alg(\bf{R}^\rm{u}_\bb{Q}) \lra \iota_!^\alg(\bb{Q}[t]) \eqcolon \bb{Q}^\fil[t].\]
Its target has a \emph{filtered group completion augmentation} \[\epsilon^\fil_\gc \colon \bb{Q}^\fil[t] \simeq \free_{E_\infty^\rm{u}}(1_! \bf{Q}) \lra 1_{\Fun(\bb{N}_\leq,\DQ)}.\] 
Composing with this, $\iota_!^\rm{alg}(\bf{R}^\rm{u}_\Q)$ is endowed with an augmentation, producing an object of $\Alg^\aug_{E_\infty^\rm{u}}(\Fun(\bb{N}_{\leq},\DQ))$. Taking augmentation ideals and applying functor $\cot_{E^\rm{nu}_\infty}$ we get a filtered object. The associated spectral sequence is the rank spectral sequence.

Before describing its properties, we need to introduce some further notation. As in the previous section, we assume $\bf{R}^\rm{u}_\bb{Q}(0) \simeq \bb{Q}$. Using rectification and Koszul duality, we may write 
\[\bf{R}_\Q^\rm{u} \simeq (\rm{Com}^\rm{u}(\bf{L}), d_\bf{L}+ d_\Omega) \in \Alg_{E_\infty^\rm{u}}(\Fun(\N,\Ch_\Q)),\] 
where we take the unital version of the cobar construction instead. As explained in \cite[Section 9.4]{KRS1}, the shifted Lie coalgebra $\bf{L} \in \coAlg_{s \, \coLie}(\Fun(\N,\Ch_\Q))$ splits additively (though not necessarily as shifted dg-Lie coalgebras) as $\bf{L}\simeq \Q\{\sigma\} \oplus \bf{L}'$, where $|\sigma|=(1,0)$ and $\bf{L}'$ is rankwise connected. Here $\sigma$ represents a generator of the group $H_{1,0}(\bf{R}^\rm{u}_\Q) \cong \Q$ after passing to $E_\infty$-homology. The $\sigma$-\emph{component of the (shifted) cobracket}, $\delta_\sigma \colon\bf{L}' \to \Sigma (\bb{Q}\{\sigma\} \otimes \bf{L}') \cong (\Sigma 1_! \Q) \otimes \bf{L}' \to (\Sigma 1_! \Q) \otimes \bf{L}$ is defined as
\[\bf{L}' \lra \bf{L} \xrightarrow{\delta} \Sigma S^2 \bf{L} \xrightarrow{\rm{proj}} \Sigma (\bb{Q}\{\sigma\} \otimes \bf{L}').\]
For notational convenience, we extend $\delta_\sigma$ to $\bf{L}$ by requiring it to vanish on $\sigma$.

Then, \cite[Section 9.3]{KRS1} together with \cite[Lemma 9.3]{KRS1} and the identification $H_{n,d}(\bf{L})=H_{n,d}^{E_\infty}(\bf{R}_\Q)$, with $\bf{R}_\Q$ the augmentation ideal of $\bf{R}^\rm{u}_\Q$, give the following result. It uses the same rank spectral sequence indexing convention as the canonical multiplicative spectral sequence, and $\bf{R}^\gc$ denote the spectrum obtained by group completion of $\bf{R}^\rm{u}$ (or $\bf{R}$).

\begin{lemma} \label{lem: rank SS}
    There is a strongly convergent spectral sequence
    \[E^1_{n,d}= H_{n,d}^{E_\infty}(\bf{R}_\Q) \Longrightarrow \pi_d(\bf{R}^\gc) \otimes \Q\]
    whose differentials $d^r$ of bidegree $(-r,-1)$ and so that there is a commutative square
    \[\begin{tikzcd} E^1_{n,d}=H_{n,d}^{E_\infty}(\bf{R}_\Q) \rar{d^1} \dar{\cong} & E_{n-1,d-1}^1=H^{E_\infty}_{n-1,d-1}(\bf{R}_\Q) \dar{\cong} \\[-5pt]
    H_{n,d}(\bf{L}) \rar{\delta_\sigma} & H_{n,d}((\Sigma 1_! \Q) \otimes \bf{L})\end{tikzcd}\]
    where the vertical isomorphisms are as in \eqref{eqn:einfty-homology-l}.
\end{lemma}

\section{The rank spectral sequence for general linear groups} \label{sec: rank SS for BGL}

In order to prove \cref{thm: disprove Rognes}, we need to analyse the second column in greater detail and in particular to understand $H_{2,6}^{E_\infty}(\BGLb(F)_\Q)$. We will do so by combining techniques of \cite[Section 9.1.2]{GKRW20}, the splittings of \cite{KRS1} and the computations of \cite{borelyang}.

\subsection{The rank spectral sequence for general linear groups over a field} We specialise \cref{sec: rank SS} to $\BGLb(F)^\rm{u} \in \Alg_{E_\infty^\rm{u}}(\Spc)$, which satisfies $\BGLb(F)^\rm{u}(n) \cong \BGL_n(F)$ and thus $\pi_0(\BGLb(F)^\rm{u}) \cong \N$. Then the rank spectral sequence of \cref{lem: rank SS} takes the form
\[E^1_{n,d}=H^{E_\infty}_{n,d}(\BGLb(F)_\Q) \cong H_{d-(2n-2)}(\GL_n(F);\StL_n(F)_\bb{Q}) \Longrightarrow K_d(F)_\Q,\]
where the $d^r$-differential has bidegree $(-r,-1)$ and $d^1=\delta_\sigma$. We need several further properties \cite[Section 9]{KRS1}:
\begin{enumerate}[\noindent (i)]
    \item \textbf{Actions and splittings.} Multiplication by diagonal matrices makes this into a spectral sequence of $\Lambda^*F^\times_\Q$-modules. On the $E^1$-page this can be described as follows: \cite[Lemma 6.1, Lemma 6.2, Section 9.5.2]{KRS1} give splittings
    \[E^1_{n,d} \cong (H_{*-2n+2}(\rm{PGL}_n(F);\StL_n(F)_\Q) \otimes \Lambda^* F^\times_\Q)_d\]
    which are compatible with the $\Lambda^* F^\times_\Q$-module structure and the $d^1$-differentials, up to some overall nonzero multiplicative constants depending on $n,d$. 
    \item \textbf{Involution.} Duality, which is given in terms of matrices by $A \mapsto (A^t)^{-1}$, induces an involution on this spectral sequence. On the abutment this agrees with Adams operation $\psi^{-1}$, and on the $E^1$-page the splittings in the previous point are compatible with the involution. We will need three facts about this involution. Firstly, by \cite[Lemma 9.6]{KRS1} the involution acts by $+1$ on $H_*(\rm{PGL}_2(F);\StL_2(F)_\Q)$. Secondly, on the entries $E^1_{n,2n-1} \cong H_1(\GL_n(F),\StL(F)_\Q) \eqcolon \scr{G}_n(F)$ it acts by $(-1)^n$\cite[Theorem 8.3]{KRS1}. Finally, it acts on $F^\times$ by $x \mapsto x^{-1}$. 
    \item \textbf{Low degrees.} Firstly, in low dimensions one has more classical descriptions $\scr{G}_1(F)=F^\times_\Q$, $\scr{G}_2(F)=B_2(F)$ and $\scr{G}_3(F)=B_3(F)$, see \cite[Theorem C.c]{KRS1}. Secondly, by \cite[Proposition 10.5(v)]{KRS1}, there is an isomorphism $H_2(\rm{PGL}_2(F);\StL_2(F)_\Q) \cong \smash{K^{(2)}_4(F)_\Q}$ to the $2$nd Adams eigenspace of $K_4(F)_\bb{Q}$. This vanishes for a number field $F$ by the work of Borel \cite{BorelStable}, or more generally for a field for which the Beilinson-Soul\'{e} vanishing conjecture is true.
\end{enumerate}

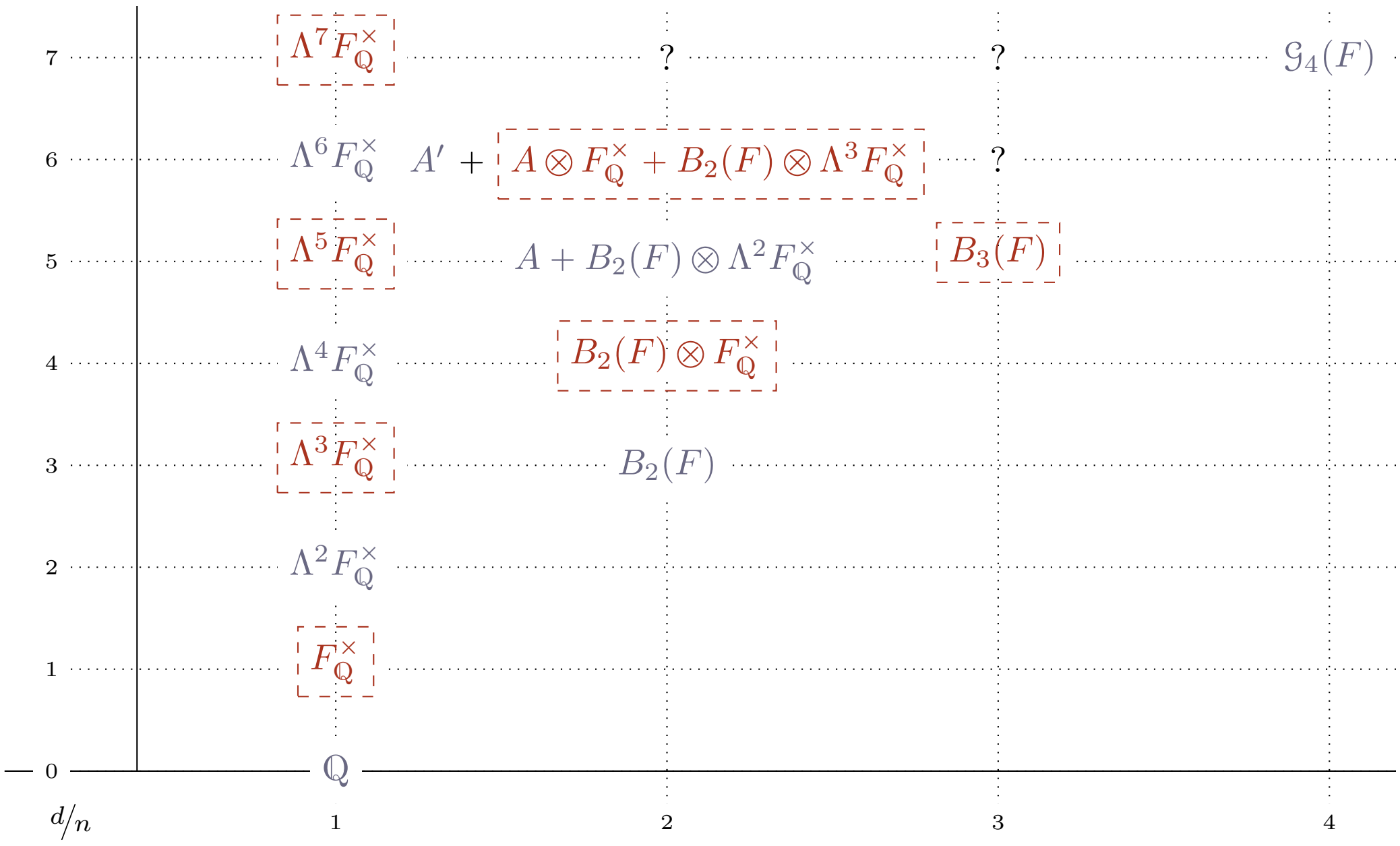
\begin{figure}
	\begin{tikzpicture}[xscale=1.3]
	\begin{scope}
	\clip (0,-1) rectangle ({2.5*4+.5},7.5);
	\draw (0,0)--(12,0);
	\draw (1,0) -- (1,9);
	\foreach \s in {0,...,7}
	{
		\draw [dotted] (0.5,\s)--(12,\s);
		\node [fill=white] at (0.5,\s) [left] {\tiny $\s$};
	}
	\foreach \s in {1,...,5}
	{
		\draw [dotted] ({2.5*\s},-0.5)--({2.5*\s},8.5);
		\node [fill=white] at ({2.5*\s},-.5) {\tiny $\s$};
	}
	
	\node [fill=white] at (2.5,0) {\textcolor{Periwinkle!50!black}{$\ds{Q}$}};
	\node [fill=white] at (2.5,1) {\mahoganydashed{$F^\times_\Q$}};
	\node [fill=white] at (2.5,2) {\textcolor{Periwinkle!50!black}{$\Lambda^2 F^\times_\Q$}};
	\node [fill=white] at (2.5,3) {\mahoganydashed{$\Lambda^3 F^\times_\Q$}};
	\node [fill=white] at (2.5,4) {\textcolor{Periwinkle!50!black}{$\Lambda^4F^\times_\Q$}};
	\node [fill=white] at (2.5,5) {\mahoganydashed{$\Lambda^5 F^\times_\Q$}};
	\node [fill=white] at (2.5,6) {\textcolor{Periwinkle!50!black}{$\Lambda^6 F^\times_\Q$}};
    \node [fill=white] at (2.5,7) 
    {\mahoganydashed{$\Lambda^7 F^\times_\Q$}};

	\node [fill=white] at (5,3) {\textcolor{Periwinkle!50!black}{$B _2(F)$}};
	\node [fill=white] at (5,4) {\mahoganydashed{$B_2(F) \otimes F^\times_\Q$}};
	\node [fill=white] at (5,5) {\textcolor{Periwinkle!50!black}{$A + B_2(F) \otimes \Lambda^2 F^\times_\Q$}};
    \node[fill=white] at (5,6)
    {\textcolor{Periwinkle!50!black}{$A'$} $+$ \mahoganydashed{$A \otimes F^\times_\Q + B_2(F) \otimes \Lambda^3 F^\times_\Q$}};
	\node [fill=white] at (5,7) {?};

	\node [fill=white] at (7.5,5) {\mahoganydashed{$B_3(F)$}};
	\node [fill=white] at (7.5,6) {?};
    \node[fill=white] at (7.5,7) {?};

    \node [fill=white] at (10,7) {\textcolor{Periwinkle!50!black}{$\scr{G}_4(F)$}};
	
	\node at (0.5,-.5) {$\nicefrac{d}{n}$};
	\end{scope}
	\end{tikzpicture}
	\caption{The $E^1$-page $E^1_{n,d}$ of the rank spectral sequence, converging to $K_d(F)_\Q$. The colours denote the \textcolor{Periwinkle!50!black}{$+1$-eigenspaces} and \mahoganydashed{$-1$-eigenspaces}. We write $+$ for $\oplus$. The $d^r$-differential has bidegree $(-r,-1)$ and necessarily sends $\pm 1$-eigenspaces to $\pm 1$-eigenspaces.}
	\label{fig:rankgl}
\end{figure}

Combining all the above with \cite[Section 10.1]{KRS1}, the $E^1$ page has the form of \cref{fig:rankgl} for any field $F$ satisfying the Beilinson-Soul\'{e} vanishing conjecture (we only need that $K_4^{(2)}(F)_\Q = 0$); we will assume this from now on. In it, we use the abbreviations
\begin{equation}\label{eqn:a-aprime} A \coloneq H_3(\PGL_2(F);\StL_2(F)_\Q) \quad \text{and} \quad A' \coloneq H_4(\rm{PGL}_2(F);\StL_2(F)_\Q).\end{equation} Observe that \cref{fig:rankgl} implies there is an isomorphism of $(+1)$-eigenspaces
\begin{equation} \label{eqn plus eigenspace identification}
A' \cong (E^1_{2,6})^+ \cong (H_{2,6}^{E_\infty}(\BGLb(F)_\Q))^+.\end{equation}
This identification will play a central role in our argument. 

\subsection{The second column for general fields} \label{sec: second column general fields}

In this subsection we will give a more explicit description of the second column of the rank spectral sequence following  \cite[Section 9.1.2]{GKRW20}, valid for any field $F$. We define 
\[\BGMb(F) \coloneq \free_{E_\infty^\rm{nu}}(1_! \rm{B}F^\times) \in \Alg_{E_\infty^\rm{nu}}(\Fun(\N,\Spc))\]
and let $\BGMb(F)_\Q$ denote its rationalisation. We have that $\BGMb(F)(n)$ is the classifying space of the group $\rm{GM}_n(F) \cong \fr{S}_n \ltimes (F^\times)^n$ of \emph{monomial $(n \times n)$-matrices}, i.e.~those that have a unique non-zero entry in each row and column. There is a canonical algebra map $\BGMb(F) \to \BGLb(F)$, adjoint to $\rm{B}F^\times \xrightarrow{\simeq} \BGL_1(F)= 1^*\rm{fgt}_{E_\infty^\rm{nu}}(\BGLb(F))$, which rankwise is induced by the inclusions $\rm{GM}_n(F) \hookrightarrow \GL_n(F)$. Since the centre of $\GL_n(F)$ is contained in $\rm{GM}_n(F)$, we can define a group of \emph{projective monomial matrices} which fits into the short exact sequence
\[1 \lra F^\times \lra \rm{GM}_n(F) \lra \rm{PGM}_n(F) \lra 1.\]
The analogue of \cite[Lemma 6.1]{KRS1} shows that $(\rm{pr},\det) \colon \rm{GM}_n(F) \to \rm{PGM}_n(F) \times F^\times$ induces an splitting isomorphism compatible with that for $H_*(\GL_n(F);\Q)$
\[H_*(\rm{GM}_n(F);\Q) \overset{\cong}\lra H_*(\rm{PGM}_n(F);\Q) \otimes \Lambda^* F^\times_\Q.\]
There are canonical maps from homology to $E_\infty$-homology in the long exact sequences for the pair $(\BGLb(F)_\Q,\BGMb(F)_\Q)$ and in rank $n=2$ these take the form
\[\begin{tikzcd} \compactcdots \rar &[-15pt] H_d(\rm{GM}_2(F);\Q) \rar \dar &[-12pt] H_d(\GL_2(F);\Q) \rar \dar &[-8pt] H_d(\GL_2(F),\rm{GM}_2(F);\Q) \dar \rar &[-15pt] \compactcdots \\[-5pt]
\compactcdots \rar & H^{E_\infty}_{2,d}(\BGMb(F)_\Q) = 0 \rar & H^{E_\infty}_{2,d}(\BGLb(F)_\Q) \rar{\cong} &  H^{E_\infty}_{2,d}(\BGLb(F)_\Q,\BGMb(F)_\Q) \rar & \compactcdots\end{tikzcd}\]
and \cite[Section 9.1.2]{GKRW20} says that the composition of the right vertical map is an isomorphism. This yields the main statement of the next lemma and part \eqref{enum:second-column-i}, whereas \eqref{enum:second-column-ii} is a direct consequence of the constructions since both splittings are induced by $(\pr,\det)$.

\begin{lemma} \label{lem:second-column} There are natural isomorphisms 
    \[H_{d}(\GL_2(F),\rm{GM}_2(F);\Q) \overset{\cong}\lra H_{2,d}^{E_\infty}(\BGLb(F)_\Q) \cong H_{d-2}(\GL_2(F);\StL_2(F)_\Q)\]
with the following properties:
    \begin{enumerate}[(i)]
        \item \label{enum:second-column-i} Under this isomorphism, the canonical map $\rm{can} \colon H_{2,d}(\BGLb(F)_\Q) \to H_{2,d}^{E_\infty}(\BGLb(F)_\Q)$ agrees with the map $H_d(\GL_2(F);\Q) \to H_d(\GL_2(F),\rm{GM}_2(F);\Q)$ in the long exact sequence of a pair.
        \item \label{enum:second-column-ii} These isomorphisms are compatible with the splittings, and restrict to an isomorphism
        \[H_d(\PGL_2(F),\rm{PGM}_2(F);\Q) \overset{\cong} \lra H_{d-2}(\PGL_2(F);\StL_2(F)_\Q).\]
    \end{enumerate}
\end{lemma}

We give a description of the domain in part \eqref{enum:second-column-ii}:

\begin{lemma}\label{lem:second-column-iii} For $d$ even, there is an exact sequence
    \[\Lambda^d F^\times_\Q \lra H_d(\rm{PGL}_2(F);\Q) \lra H_d(\rm{PGL}_2(F),\rm{PGM_2}(F);\Q) \lra 0.\]
\end{lemma}

  \begin{proof}There is a short exact sequence
    \[1 \lra F^\times \lra \rm{PGM}_2(F) \to \fr{S}_2 \to 1\]
    where the first map is given by $x \in F^\times \mapsto \begin{bsmallmatrix}
        x & 0 \\ 0 & 1
    \end{bsmallmatrix}$ and the second map records the underlying permutation. This is splits by sending the nonidentity permutation to $\begin{bsmallmatrix}
        0 & 1 \\ 1 & 0
    \end{bsmallmatrix}$ and hence the $\Z/2$ action on $F^\times$ is given by $x \mapsto x^{-1}$. Thus, the Lyndon–-Hochschild--Serre spectral sequence with $\Q$-coefficients collapses to an isomorphism \[H_*(\rm{PGM}_2(F);\Q) \cong \Lambda^\rm{ev} F^\times_\bb{Q}\]
    to the even exterior powers in $\Lambda^* F^\times_\bb{Q}$. Thus the map $x \in F^\times \mapsto \begin{bsmallmatrix}
        x & 0 \\ 0 & 1
    \end{bsmallmatrix}
    $ is surjective in rational homology, and an isomorphism in even degrees. For even $d$, the long exact sequence of the pair $(\PGL_2(F),\rm{PGM}_2(F))$ is thus simplies to desired form.\end{proof}

\subsection{The second column for number fields} \label{sec: number fields second column}
For a number field we can in fact give more explicit descriptions of $H_{2,*}^{E_\infty}(\BGLb(F)_\Q)$ by combining the above with the work of Borel and Yang \cite{borelyang}. Throughout this subsection $F$ denotes a number field.

\medskip

We will first explain the parts of \cite{borelyang} that are relevant here, using the notation from \cite[Section 5.2]{KRS2}.  First, for $n \ge 1$, the van Est isomorphism gives Hopf algebra isomorphisms
\[H^*_\rm{cts}(\GL_n(\C);\R) \cong H^*(\mathfrak{gl}_n(\C),\mathfrak{u}_n) \cong H^*(\rm{U}(n);\R) \cong \Lambda^*_\R \langle \ol{c}_{n,1}, \ol{c}_{n,3},\compactcdots, \ol{c}_{n,2n-1} \rangle,\] 
where $\ol{c}_{n,2i-1}$ has degree $2i-1$ and has the following properties:
\begin{enumerate}[\noindent (1)]
    \item It is primitive with respect to the coproduct induced by the group multiplication in $\GL_n(\C)$.
    \item It is stable, i.e.~if $j_{m,n} \colon \GL_m(\C) \hookrightarrow \GL_n(\C)$ denotes the standard inclusion we have
    \[j_{m,n}^*(\ol{c}_{n,2i-1})= \begin{cases}
    \ol{c}_{m,2i-1} & \text{if } i \le m \\
    0 & \text{otherwise}\end{cases}.\]
    \item Complex conjugation on $\GL_n(\C)$ acts by $(-1)^i$ on $\ol{c}_{n,2i-1}$.
    \item If $i$ is even $\ol{c}_{n,2i-1}$ vanishes when restricted to $\GL_n(\R)$.
    \item The class $\ol{c}_{n,2i-1}$ is pulled back from $H_\rm{cts}^*(\PGL_n(\C);\R)$ for $i \ge 2$. 
\end{enumerate}
The above properties can be shown by naturality of the van Est isomorphism and the fact that $\ol{c}_{n,2i-1}$ transgresses to the $i$-th Chern class in $H^*(\rm{BU}(n);\R)$, see \cite[Section 5.4]{KRS2} and \cite[Sections 2, 4]{KRS3}.
   
Given a number field $F$ and a complex embedding $\nu \colon F \hookrightarrow \C$, one can pull back these classes to obtain classes $\nu^* \ol{c}_{n,2i-1} \in H^*(\rm{B}\GL_n(F);\R)$ for $1 \le i \le n$. These classes are stable, vanish if $i$ is even and $\nu$ is real, and satisfy $\nu^* \ol{c}_{n,2i-1}=(-1)^i \ol{\nu}^* \ol{c}_{n,2i-1}$ if $\ol{\nu}$ is the complex conjugate of $\nu$. Then following \cite{borelyang} and \cite[Section 5.1]{KRS2} we define the $\R$-algebra
\[S^\bullet_2(F) \coloneq \bigotimes_{[\nu: F \hookrightarrow \C]}\Lambda^*_\R \R\{\ol{c}_{2,3}\},\]
where the tensor product is taken over conjugacy classes of nonreal complex embeddings of $F$. By definition, this is an exterior algebra on $r_2$ generators in degree $3$.  

Now we can consider the map $\prod_{[\nu \colon F \hookrightarrow \C]} \nu \colon \GL_2(F) \to \prod_{[\nu \colon F \hookrightarrow \C]} \GL_2(\C)$, where product is taken over conjugacy classes of nonreal complex embeddings. Pulling back the class $\ol{c}_{2,3}$ from each factor induces an algebra homomorphism 
\[S_2^\bullet(F) \xrightarrow{\Phi_F} H^*(\rm{GL}_2(F);\R).\]
The proof of \cite[Theorem 7.5]{borelyang} says that restriction from $\GL_2(F)$ to $\SL_2(F)$ induces an algebra isomorphism
\[\rm{res} \circ \Phi_F \colon S^\bullet_2(F) \xrightarrow{\simeq} H^*(\rm{SL}_2(F);\R)^{F^\times}.\]

\begin{proposition} \label{prop:homology-sl2} The map $\pr^* \colon H^*(\rm{PGL}_2(F);\R) \to H^*(\rm{GL}_2(F);\R)$ is injective and its image agrees with $\Phi_F(S_2^\bullet(F))$.\end{proposition}

\begin{proof}For the injectivity, we prove that the composition $\SL_2(F) \hookrightarrow \GL_2(F) \xrightarrow{\rm{pr}} \PGL_2(F)$
    induces an algebra isomorphism 
    \[H^*(\rm{PGL}_2(F);\R) \overset{\cong}\lra H^*(\rm{SL}_2(F);\R)^{F^\times} \cong S_2^\bullet(F).\]
To do so, consider the short exact sequence $1 \to \{\pm \rm{id}\} \to \SL_2(F) \overset{\rm{pr}}\to \rm{PSL}_2(F) \to 1$. The Lyndon--Hoshschild--Serre spectral sequence with $\R$-coefficients yields an isomorphism
    \[\pr^* \colon H^*(\rm{PSL}_2(F);\R) \overset{\cong}\lra H^*(\rm{SL}_2(F);\R).\]
Next consider the short exact sequence $1 \to \rm{PSL}_2(F) \overset{\rm{inc}}\lra \PGL_2(F) \overset{\det}\lra \tfrac{F^\times}{\rm{Sq}(F^\times)} \to 1,$ where $\rm{Sq}(F^\times) \coloneq \{x^2 \mid x \in F^\times\} \subseteq F^\times$ is the subgroup of squares. The Lyndon--Hochschild--Serre spectral sequence with $\R$-coefficients  collapses, as we are working with $\bb{R}$-coefficients and $\frac{F^\times}{\rm{Sq}(F^\times)}$ is abelian and primary $2$-torsion, to an isomorphism
    \[\rm{inc}^* \colon H^{*}(\rm{PGL}_2(F);\R) \overset{\cong}\lra \smash{H^{*}(\rm{PSL}_2(F);\R)^{\tfrac{F^\times}{\rm{Sq}(F^\times)}}}.\]
Combining these and using that $\rm{Sq}(F^\times)$ acts trivially on $H^*(\rm{BSL}_2(F);\R)$ because it can be represented by conjugation with the element $\rm{diag}(x,x)$, we obtain the required isomorphism
     \[H^{*}(\rm{PSL}_2(F);\R)^{\frac{F^\times}{\rm{Sq}(F^\times)}} \overset{\cong}\lra H^{*}(\rm{SL}_2(F);\R)^{F^\times}.\]

     To identify the image of $\pr^*$, note that given $\nu \colon F \hookrightarrow \C$ there is a commutative diagram 
     \[\begin{tikzcd}
        \GL_2(F) \dar[swap]{\rm{pr}} \rar{\nu} & \GL_2(\C) \dar{\rm{pr}}\\[-5pt]
        \PGL_2(F) \rar{\nu} & \PGL_2(\C).
     \end{tikzcd}\]
     The class $\ol{c}_{2,3} \in H^3(\rm{GL}_2(\C);\R)$ is pulled back from $H^3(\rm{PGL}_2(\C);\R)$, so varying $\nu$ we obtain an inclusion $\Phi_F(S^\bullet_2) \subseteq \rm{pr}^*(H^*(\rm{PGL}_2(F);\R))$. As both are finite-dimensional subalgebras of $H^*(\rm{GL}_2(F);\R)$ of the same dimension by the previous part, they must agree.\end{proof}

Using the above we can prove the main result of this subsection. 

\begin{lemma} \label{lem: even degrees second column for number fields}
    If $F$ is a number field and $d>0$ is even, then the natural maps 
    \[H_{d}(\PGL_2(F);\Q) \overset{\cong}\lra H_d(\rm{PGL}_2(F),\rm{PGM}_2(F);\Q) \cong H_{d-2}(\PGL_2(F);\StL_2(F)_\Q)\]
    are isomorphisms. 
\end{lemma}

\begin{proof}
    By \cref{lem:second-column-iii} it suffices to show that $H_d(F^\times;\Q) \to H_d(\rm{PGL}_2(F);\Q)$ vanishes, or dually that $H^d(\rm{PGL}_2(F);\Q) \to H^d(F^\times;\Q)$ vanishes. By extension of scalars to $\R$, it suffices to show that $H^d(\rm{PGL}_2(F);\R) \to H^d(F^\times;\R)$ vanishes instead.

    The map $F^\times \to \rm{PGL}_2(F)$ factors as 
    \[F^\times \overset{i}\lra \GL_2(F) \overset{\rm{pr}}\lra\PGL_2(F),\] with $i$ is inclusion $x \mapsto \begin{bsmallmatrix}
        x & 0 \\ 0 & 1
    \end{bsmallmatrix}$ and $\rm{pr}$ the projection. By \cref{prop:homology-sl2}, if $\alpha \in H^*(\rm{PGL}_2(F);\R)$ then $\rm{pr}^* \alpha \in H^*(\rm{GL}_2(F);\R)$ is a polynomial in the classes $\nu^*(\ol{c}_{2,3})$. Thus, it suffices to prove that $i^* \nu^*(\ol{c}_{2,3}) =0$ for any nonreal complex embedding $\nu$. However, the diagram 
    \[\begin{tikzcd}
        F^\times \rar{i} \dar[swap]{\nu} & \GL_2(F) \dar{\nu} \\[-5pt]
        \C^\times \rar{j_{1,2}} & \GL_2(\C)
    \end{tikzcd}\]
    commutes, and from the stability property for the classes $\ol{c}_{n,2i-1}$, it follows that $j_{1,2}^* \ol{c}_{2,3}=0$.
\end{proof}

We next give a description of $(H_{2,6}^{E_\infty}(\BGLb(F)_\Q))^+$ for $F$ a number field. 

\begin{corollary} \label{cor:Aprime-number-fields-k3} There is an isomorphism $(H_{2,6}^{E_\infty}(\BGLb(F)_\Q))^+ \cong \Lambda^2 K_3(F)_\Q$.
\end{corollary}

\begin{proof}We first recall the Borel regulator map on $K_3$. The stable class $\ol{c}_{\infty,3} \in H^3(\GL_\infty(\C);\R)$ defines a \emph{Borel regulator map} as the composition
\[K_3(\C)_\Q \hookrightarrow H_3(\rm{B}\GL_\infty(\C);\Q) \xrightarrow{ \langle \ol{c}_{\infty,3}, - \rangle} \R,\]
where the first map is given by identifying $K_3(\C)_\Q$ with the primitives in the stable homology. Using each $\nu$ to map $K_3(F)_\Q \to K_3(\C)_\Q$ and then evaluate against $\ol{c}_{\infty,3}$, we get a map 
\[K_3(F)_\Q \xrightarrow{\rm{reg}_\rm{Bo}} \bigoplus_{[\nu \colon F \hookrightarrow \C]} \R \cong \R^{r_2},\]
where $\nu$ runs as before over conjugacy classes of nonreal complex embeddings. Borel proved that this map is an isomorphism after tensoring $K_3(F)_\Q$ with $\R$  \cite{BorelStable}. Hence the map
\begin{align*} S_2^3(F) &\lra \rm{Hom}_\Q(K_3(F)_\Q;\R) \\
[\nu] &\longmapsto \langle \nu^*(\ol{c}_{\infty,3}),- \rangle \end{align*}
is an isomorphism of $\R$-vector spaces. 

\medskip

Combining \eqref{eqn:a-aprime}, \eqref{eqn plus eigenspace identification}, and \cref{lem: even degrees second column for number fields}, it suffices to compute $H_6(\rm{PGL}_2(F);\Q)$. By dualising the isomorphism in the proof of \cref{prop:homology-sl2}, we obtain an isomorphism $H_*(\rm{PGL}_2(F);\R) \cong  \rm{Hom}_\R(S_2^\bullet(F);\R)$. Taking homological degree $6$, we get 
    \[H_6(\rm{PGL}_2(F);\R) \cong \rm{Hom}_\R(S_2^6(F);\R)= \rm{Hom}_\R(\Lambda_\R^2 S_2^3(F);\R) \cong \Lambda^2_\R\rm{Hom}_\R(S_2^3(F);\R),\]
where the last step uses that $S_2^3(F)$ is finite-dimensional. The above discussion gave an isomorphism $S_2^3(F) \cong \rm{Hom}_\Q(K_3(F)_\Q;\R)$, and dualising we get an isomorphism $\rm{Hom}_\R(S_2^3(F);\R) \cong K_3(F)_\Q \otimes_\Q \R$, using that $K_3(F)_\Q$ is finite-dimensional. Thus, combining these results we obtain an isomorphism that implies the result
\[H_6(\rm{PGL}_2(F);\R)= H_6(\rm{PGL}_2(F);\Q) \otimes_\Q \R \cong \Lambda_\R^2(K_3(F)_\Q \otimes_\Q \R) \cong (\Lambda^2_\Q K_3(F)_\Q) \otimes_\Q \R.\qedhere\]
\end{proof}

This yields a criterion that an element of $(H^{E_\infty}_{2,6}(\BGLb(F)_\bb{Q}))^+$ vanishes.

\begin{lemma}\label{lem:detect} \,
\begin{enumerate}[\noindent (i)] \item \label{enum:detect-i} $(H_{2,6}^{E_\infty}(\BGLb(F)_\Q))^+$ lies in the image of the map $H_{2,6}(\BGLb(F)_\Q) \to H_{2,6}^{E_\infty}(\BGLb(F)_\Q)$. 
\item \label{enum:detect-ii} Let $y \in (H_{2,6}^{E_\infty}(\BGLb(F)_\Q))^+$  and let $\widetilde{y} \in H_{2,6}(\BGLb(F)_\Q)$ be a lift along this map. If $\langle \nu_1^* \ol{c}_{2,3} \cup \nu_2^* \ol{c}_{2,3},\widetilde{y} \rangle = 0$ for all complex embeddings $\nu_1, \nu_2 \colon F \hookrightarrow \C$, then $y=0$.
\end{enumerate}
\end{lemma}

\begin{proof}For the first part, note that \cref{lem:second-column} identifies the canonical map with the map $H_6(\rm{GL}_2(F);\Q) \to H_6(\rm{GL}_2(F),\rm{GM}_2(F);\Q)$ and under this, projection the $(+1)$-eigenspace corresponds to mapping to $H_6(\rm{PGL}_2(F),\rm{PGM}_2(F);\Q)$. Now consider
    \[H_6(\rm{GL}_2(F);\Q) \xrightarrow{\rm{pr_*}} H_6(\rm{PGL}_2(F);\Q) \overset{\rm{inc}_*}\lra H_6(\rm{PGL}_2(F),\rm{PGM}_2(F);\Q)\]
    and observe that the first map is surjective by the existence of splitting, see \cite[Lemma 6.1]{KRS1}, and the second one is an isomorphism by \cref{lem: even degrees second column for number fields} for $d=6$.

For the second part, note that $\widetilde{y} \in H_6(\rm{GL}_2(F);\Q)$ lifts $y \in H_6(\rm{PGL}_2(F),\rm{PGM}_2(F);\Q)$ means $\rm{inc}_* \circ \rm{pr}_* (\widetilde{y})=y$. Since $\rm{inc}_*$ is an isomorphism by \cref{lem:second-column-iii} with $d=6$, dually $\rm{inc}^* \colon H^6(\rm{PGL}_2(F),\rm{PGM}_2(F);\Q) \to H^6(\rm{PGL}_2(F);\Q)$ is also an isomorphism. \cref{prop:homology-sl2} tells us that
     \[\rm{pr}^*(H^6(\rm{PGL}_2(F);\Q)) \otimes_\Q \R = \Phi_F(S_2^6(F)) \subseteq H^6(\rm{GL}_2(F);\R),\] 
    so this is spanned by classes $(\nu_1^* \ol{c}_{2,3} \cup \nu_2^* \ol{c}_{2,3})$ for complex embeddings $\nu_1,\nu_2$. 
     Thus, the assumption on $\widetilde{y}$ implies that that $\langle \alpha, \widetilde{y} \rangle=0$ for any $\alpha \in \rm{im}(\rm{pr}^*)= \rm{im}(\rm{pr}^* \circ \rm{inc}^*)$, so that 
     \[\langle \alpha', \rm{inc}_* \circ \rm{pr}_* (\widetilde{y}) \rangle = \langle \alpha', y \rangle =0\]
     for any $\alpha' \in H^6(\rm{PGL}_2(F),\rm{PGM}_2(F);\R)$. Thus, $y=0$, as required. 
\end{proof}

\section{Proof of \cref{thm: disprove Rognes}}

In this section we will combine the results of the previous sections to prove our main theorem. Recall that $F$ is a number field with $r_2$ conjugacy classes of nonreal complex embeddings. We will begin with a result about a $d^2$- and $d^1$-differential. 

\begin{lemma} \label{lem: d2 surjective}
   There are no differentials leaving $(E^1_{2,6})^+$, and the only possible differentials arriving at the $(+1)$-eigenspace of position $(2,6)$ are:
   \begin{enumerate}[(i)]
       \item $d^1 \colon  (E^1_{3,7})^+ \to (E^1_{2,6})^+$. 
       \item $d^2 \colon (E^2_{4,7})^+ \subseteq \scr{G}_4(F) \to (E^2_{2,6})^+=\smash{\tfrac{(E^1_{2,6})^+}{d^1((E^1_{3,7})^+)}}$. 
   \end{enumerate}
Moreover, $d^2$ is surjective. 
\end{lemma}

\begin{proof}
    This follows directly by the geometry of the rank spectral sequence together with the involution action, see \cref{fig:rankgl} and the fact that $K_6(F)_\Q=0$ \cite{BorelStable}, so $E^\infty_{2,6}=0$ and hence $(E^\infty_{2,6})^+=0$.
\end{proof}

\begin{proposition} \label{prop: d1 vanishes}
The differential $d^1 \colon (E^1_{3,7})^+ \to (E^1_{2,6})^+$ vanishes. 
\end{proposition}

We postpone the proof of \cref{prop: d1 vanishes} and first prove our main result. 

\begin{proof}[Proof of \cref{thm: disprove Rognes}]
    From \cref{lem: d2 surjective} and \cref{prop: d1 vanishes}, we get 
    \[(E^2_{3,6})^+ \cong (E^1_{3,6})^+ \subseteq \rm{im}\big(d^2 \colon E^2_{4,7} \to E^2_{3,6}\big).\] 
    By \cref{cor:Aprime-number-fields-k3} we have $(E^1_{3,6})^+ \cong \Lambda^2 K_3(F)_\Q$, which is a $\Q$-vector space of dimension $\binom{r_2}{2}$ \cite{BorelStable}, hence nonzero for $r_2 \ge 2$. This gives the desired statements about total degree $6$ and $d^2$-differentials in the rational rank spectral sequence, while the rational motivic spectral sequence these must be vanish because of the fact that $K_6(F)_\Q$ for a number field and the collapse at the $E^2$-page.
\end{proof}

We now give the postponed proof.

\begin{proof}[Proof of \cref{prop: d1 vanishes}]
   Let $x \in (E^1_{3,7})^+ = H_{3,7}^{E_\infty}(\BGLb(F)_\bb{Q})^+$ and set $y \coloneq d^1(x) \in (E^\infty_{2,6})^+ =   H_{2,6}^{E_\infty}(\BGLb(F)_\bb{Q})^+$. We will show that $y=0$ in three steps.

   \medskip

   \noindent \emph{Step 1.} We will show that $D^1(x)= \sigma \cdot y$ in the canonical multiplicative spectral sequence. The duality involution is one of $E_\infty^\rm{nu}$-algebras and thus acts on the canonical multiplicative spectral sequences; tracing through the construction it acts on the $E^1$-page in the expected manner and thus we have that $D^1(x) \in (\scr{E}^1_{3,-2,6}) = (S^2 H_{*,*}^{E_\infty}(\BGLb(F)_\Q))_{3,6}$ lies in the $(+1)$-eigenspace. However, when we expand 
       \begin{align*}
           (S^2 H_{*,*}^{E_\infty}(\BGLb(F)_\Q))_{3,6} = &H_{1,0}^{E_\infty}(\BGLb(F)_\Q) \otimes H_{2,6}^{E_\infty}(\BGLb(F)_\Q) \\ &\oplus H_{1,1}^{E_\infty}(\BGLb(F)_\Q) \otimes H_{2,5}^{E_\infty}(\BGLb(F)_\Q) \\ &\oplus H_{1,2}^{E_\infty}(\BGLb(F)_\Q) \otimes H_{2,4}^{E_\infty}(\BGLb(F)_\Q) \\ &\oplus H_{1,3}^{E_\infty}(\BGLb(F)_\Q) \otimes H_{2,3}^{E_\infty}(\BGLb(F)_\Q)
       \end{align*}
       and inspect \cref{fig:rankgl}, we see that all these terms are in the $(-1)$-eigenspace for the involution, except for the first one (which contains a priori both positive and negative eigenspaces). The projection of $D^1(x)$ to this subgroup is the $\sigma$-component of the cobracket, and the description of the $d^1$-differential in the rank spectral sequences of \cref{lem: rank SS} gives the result. 

    \medskip

   \noindent \emph{Step 2.} Let $\widetilde{y} \in H_{2,6}(\BGLb(F)_\Q)$ be a lift of $y$ as in \cref{lem:detect} \eqref{enum:detect-i}. Then we will show that
   \[\sigma \cdot \widetilde{y} \in \rm{im}\big[\mu \colon (S^3 H_{1,*}(\BGLb(F)_\Q)_{3,6} \to H_{3,6}(\BGLb(F)_\Q)\big],\]
   where $\mu$ denotes the product induced on homology by the $E_\infty^\rm{nu}$-algebra structure. Note that we have $\sigma \in \rm{fil}^\rm{can}_{-1}H_{1,0}(\BGLb(F)_\Q)$ mapping to $\sigma \in \scr{E}^\infty_{1,-1,0}$, and $\widetilde{y} \in \rm{fil}_{-1}^\rm{can} H_{2,6}(\BGLb(F)_\Q)$ mapping to $y \in \scr{E}^\infty_{2,-1,6}$. The multiplicative structure of the spectral sequence and the fact that $\sigma \cdot y = D^1(x)$ then imply $\sigma \cdot \widetilde{y} \in \fil^\rm{can}_{-3} H_{3,6}(\BGLb(F)_\Q)$. By the vanishing of \cref{lem:can-mult-ss} \eqref{enum:can-mult-ss-i} we have that $\fil^\rm{can}_{-3} H_{3,6}(\BGLb(F)_\Q)=\scr{E}^\infty_{3,-3,6}$ is the lowest nonzero filtration step in this bidegree.

    Now recall the map of $E_\infty^\rm{nu}$-algebras $\BGMb(F)_\Q \to \BGLb(F)_\Q$ and consider the corresponding map on canonical multiplicative spectral sequences. The canonical multiplicative spectral sequence for $\BGMb(F)_\Q$ takes the form 
    \[\scr{F}^1_{n,p,d}= (S^{-p} H_{*,*}^{E_\infty}(\BGMb(F)_\Q))_{n,d} \Longrightarrow H_{n,d}(\BGMb(F)_\Q),\]
and it collapses on the first page by \cref{lem: collapse can mult SS for free algebras} because $\BGMb(F)_\Q$ is free. By construction, the map on $E_\infty$-homology from $\BGMb(F)_\Q$ to $\BGLb(F)_\Q$ is the inclusion of the part in rank $1$ of the latter and hence $\scr{F}^1_{3,-3,6} \cong \scr{E}^1_{3,-3,6}$. The collapse of $\scr{F}^\bullet$ implies that $\scr{F}^\infty_{3,-3,6}=\scr{F}^1_{3,-3,6}$ and that $\scr{F}^\infty_{3,-3,6} \to \scr{E}^\infty_{3,-3,6}$ is surjective. Again we have that $\scr{F}^\infty_{3,-3,6}= \fil^\rm{can}_{-3} H_{3,6}(\BGMb(F)_\Q)$ is the lowest nonzero filtration step in this bidegree and we may conclude that the following map is surjective
\[\fil^\rm{can}_{-3} H_{3,6}(\BGMb(F)_\Q) \cong (S^3 H_{1,*}^{E_\infty}(\BGLb(F)_\Q))_{3,6} \lra \fil^\rm{can}_{-3} H_{3,6}(\BGLb(F)_\Q),\] where we use \cref{lem: collapse can mult SS for free algebras} in the first isomorphism. This finishes the proof since 
$H_{1,*}(\BGMb(F)_\Q) \cong H_{1,*}(\BGLb(F)_\Q) \xrightarrow{\simeq }H_{1,*}^{E_\infty}(\BGMb(F)_\Q) \cong H_{1,*}^{E_\infty}(\BGLb(F)_\Q)$. 

\medskip

\noindent \emph{Step 3.} Finally we show that $\langle \nu_1^*\ol{c}_{2,3} \cup \nu_2^* \ol{c}_{2,3},\widetilde{y}\rangle=0$ for any pair of complex embeddings $\nu_1, \nu_2 \colon F \hookrightarrow \C$, and hence $y=0$ too by \cref{lem:detect} \eqref{enum:detect-ii}. By stability of the Borel classes, it suffices to prove instead that for any pair of complex embeddings we have $\langle\nu_1^* \ol{c}_{3,3} \cup \nu_2^* \ol{c}_{3,3},\sigma \cdot \widetilde{y}\rangle=0$. Step 2 tells us that $\sigma \widetilde{y} \in \rm{im}[\mu \colon (S^3 H_{1,*}(\BGLb(F)_\Q)_{3,6} \to H_{3,6}(\BGLb(F)_\Q)]$. By definition of the product in $\BGLb(F)$, this image agrees with that of $H_{6}(\rm{GM}_3(F);\Q) \to H_6(\GL_3(F);\Q)$. 

Now recall that there is a split short exact sequence $1 \to (F^\times)^3 \to \rm{GM}_3(F) \to \fr{S}_3 \to 1$. and the Lyndon--Hochschild-–Serre spectral sequence with $\Q$-coefficients induces an isomorphism
    \[H_*(\rm{GM}_3(F);\Q) \cong H_*(F^\times)^3;\Q)_{\fr{S}_3},\]
where $\fr{S}_3$ acts by permutations, and hence this image agrees with that of $H_{6}(\rm{B}(F^\times)^3;\Q) \to H_6(\BGL_3(F);\Q))$ under the diagonal inclusion $\rm{diag} \colon (F^\times)^3 \hookrightarrow \GL_3(F)$. Thus, it suffices to prove that for any pair of complex embeddings the class $(\nu_1^* \ol{c}_{3,3} \cup \nu_2^* \ol{c}_{3,3})$ pulls back to $0$ along $\rm{diag}$. To do so, consider the commutative diagram
    \[\begin{tikzcd}
        (F^\times)^3 \dar{\rm{diag}} \rar{\Delta_{(F^\times)^3}} &[20pt] (F^\times)^3 \times (F^\times)^3 \dar{\rm{diag} \times \rm{diag}} \rar{\nu_1 \times \nu_2} &[20pt] (\C^\times)^3 \times (\C^\times)^3 \dar{\rm{diag} \times \rm{diag}} \\[-5pt]
        \GL_3(F) \rar{\Delta_{ \GL_3(F) }} & \GL_3(F) \times  \GL_3(F) \rar{\nu_1 \times \nu_2}  & \GL_3(\C) \times  \GL_3(\C),
    \end{tikzcd}\]
where the maps labelled $\Delta$ are the diagonal inclusions. As $\rm{diag}^*(\nu_1^* \ol{c}_{3,3} \cup \nu_2^* \ol{c}_{3,3})$ is given by pulling back $\ol{c}_{3,3} \otimes \ol{c}_{3,3} \in H^6(\GL_3(\C) \times \GL_3(\C);\R)$ along the left-bottom composition of the diagram, it suffices to prove that $\rm{diag}^*(\ol{c}_{3,3})=0 \in H^3((\C^\times)^3;\R)$. 

To prove this, recall that $\ol{c}_{3,3}$ is pulled back from continuous cohomology so it suffices to prove that $\rm{diag}^*(\ol{c}_{3,3})=0 \in H^3_\rm{cts}((\C^\times)^3;\R)$. However, both $H^*_\rm{cts}((\C^\times)^3;\R)$ and $H^*_\rm{cts}(\GL_3(\C);\R)$ are Hopf algebras, with product given by cup product and coproduct induced by the corresponding group multiplication. The map $\rm{diag}^*$ is a Hopf algebra homomorphism because $\rm{diag}$ is a continuous group homomorphism. Moreover, the class $\ol{c}_{3,3} \in H^*_\rm{cts}(\GL_3(\C);\R)$ is primitive, so $\rm{diag}^*(\ol{c}_{3,3}) \in H^*_\rm{cts}((\C^\times)^3;\R)$ is also primitive. By the K\"unneth formula for continuous cohomology and the computation for $H^*_\rm{cts}(\C^\times;\R)=\Lambda^*_\bb{R} \R\{\ol{c}_{1,1}\}$ we see that the primitives in $H^3_\rm{cts}((\C^\times)^3;\R)$ vanish, implying the result. 
\end{proof}

\appendix

\section{Comparison of rank filtrations} \label{app:rank-ss-comparison} In this appendix we compare several rank filtrations, expanding on \cite[Remark 8.4]{GKRW20}. We fix a 1-category $\sf{C}$ with finite coproducts, denoted by $\vee$, and a zero object, denoted by $\ast$. We also fix a  \emph{rank function} on $\sf{C}$, i.e.~a function $\rm{rk} \colon \pi_0(\sf{C}^\simeq) \to \bb{N}$ so that $\rm{rk}(X \vee X') = \rm{rk}(X)+\rm{rk}(X')$. We define rank filtration on the following spectra and show that they agree (for the third one this requires that a certain Nesterenko--Suslin property is satisfied):
\begin{enumerate}[1.]
    \item The $N_\bullet$-construction of Segal.
    \item The iterated bar construction of Galatius--Kupers--Randal-Williams.
    \item The $S_\bullet$-construction of Waldhausen.
    \item The $U_\bullet$-construction of Campbell--Zakharevich.
\end{enumerate}

\begin{remark}It should also be equivalent to the rank filtrations in \cite{KKM} and \cite{AroneLesh} but we will not prove that here.
\end{remark}

\subsection{$N_\bullet$-construction} The first rank filtration will be on a special case of an iterated $\Gamma$-category construction for categories with finite coproducts, see \cite[\S 2]{SegalCC}.

\subsubsection{The $N_\bullet$-construction} It uses that there is a functor $\rm{Sub} \colon \Fin^\rm{op}_* \to \sf{Cat}$ given on objects by the poset of subsets of the non-basepoint elements
	\[S_+ \longmapsto \rm{Sub}(S_+) \coloneqq \{\text{poset of subsets of $S = S_+ \setminus \{\ast\}$ under inclusion}\}\]
and on morphisms by sending $f \colon S_+ \to T_+$ to the map of posets
	\[\rm{Sub}(T_+) \ni T' \longmapsto \rm{Sub}(f)(T') \coloneqq f^{-1}(T') \in \rm{Sub}(S_+).\]
The following definition first appears in \cite[\S 1]{SegalCC}:

\begin{definition}There is a functor $\Gamma_\sf{C} \colon \Fin_* \to \sf{Cat}$ given by taking $S_+$ to the full subcategory of $\rm{Fun}(\rm{Sub}(S_+),\sf{C})$ of those functors $F \colon \rm{Sub}(S_+) \to \sf{C}$ satisfying
	\begin{enumerate}[($\ast$)]
		\item for every collection of disjoint subsets $S_1,\ldots,S_r \subseteq S$ the induced map 
		\[F(S_1) \vee \cdots \vee F(S_r) \lra F(S_1 \cup \cdots \cup S_r)\]
		is an isomorphism (including $r=0$ so $F(\varnothing) \cong \ast$).
	\end{enumerate} 
	It is natural in $S_+$ through precomposition with the induced map on $\rm{Sub}(-)$, which preserves condition ($\ast$).
\end{definition}

The construction $\Gamma_\sf{C}$ is a $\Gamma$-category in the sense of \cite[Definition 2.1]{SegalCC} and so is its wide subcategory $\Gamma_\sf{C}^\simeq$. Segal extracts from this a spectrum $\bf{B}i\Gamma_\sf{C}$ in the following manner \cite[\S 1]{SegalCC}. Recall that $\rm{Gap} \colon \Delta^\rm{op} \to \Fin_*$ is the functor given on objects by
\[[n] = (0<1<\ldots<n) \longmapsto \langle n \rangle \coloneqq \{\ast,1,\ldots,n\},\]
and on morphisms by sending $\alpha \colon [n] \to [m]$ to the map of pointed finite sets
\[\langle m \rangle \ni i \longmapsto \rm{Gap}(\alpha)(i) \coloneqq \begin{cases} \ast & \text{if $i \leq \alpha(0)$ or $i>\alpha(n)$} \\
	j & \text{if $i \in [\alpha(j-1)+1,\alpha(j)]$}\end{cases} \in\langle n \rangle.\]

\begin{definition}$N_\bullet \sf{C}$ is defined as $\Gamma_\sf{C} \circ \rm{Gap}$.\end{definition}

This definition is due to Segal \cite[\S 2]{SegalCC} but the notation is due to Waldhausen \cite[\S 1.8]{Waldhausen}. Concretely, the category $n$-simplices is the full subcategory of $\rm{Fun}(\rm{Sub}(\rm{Gap}(n)),\sf{C})$ of those functors $F \colon \rm{Sub}(\langle n \rangle) \to \sf{C}$ satisfying
	\begin{enumerate}[($\ast$)]
		\item for every collection of disjoint subsets $S_1,\ldots,S_r \subseteq \langle n \rangle^\circ = \{1,\ldots,n\}$ the induced map 
		\[ F(S_1) \vee \cdots \vee F(S_r) \lra F(S_1 \cup \cdots \cup S_r)\]
		is an isomorphism.
	\end{enumerate} 

We can restrict to the wide subcategory $(N_\bullet \sf{C})^\simeq$ with same objects but restricting to natural transformations whose components are invertible. Taking the nerve to get a bisimplicial set and geometrically realising we get $B(N_\bullet \sf{C})^\simeq$. Since $\sf{C}^\simeq$ and $(N_1 \sf{C})^\simeq$ are equivalent, there is a map
\[B\sf{C}^\simeq \lra \Omega B(N\sf{C})^\simeq.\]
We can iterate the $N_\bullet$-procedure to produce iterated deloopings of $\Omega B(N\sf{C})^\simeq$: the simplicial category $N_\bullet \sf{C}$ inherits finite sums, and these are preserved by the face and degeneracy maps. We thus obtain an iterated $N_\bullet$-construction $N^k \sf{C}$ but it is more convenient to construct a $k$-fold simplicial category in a single go: $N^k_{n_1,\ldots,n_k} \sf{C}$ is equivalent to the category of functors $\rm{Sub}(\langle n_1 \rangle \wedge \cdots \wedge \langle n_k \rangle) \to \sf{C}$ satisfying that for every collection of disjoint subsets $S_1,\ldots,S_r \subseteq (\langle n_1 \rangle \wedge \cdots \wedge \langle n_k \rangle)^\circ$ the induced map
\[F(S_1) \vee \cdots \vee F(S_r) \lra F(S_1 \cup \cdots \cup S_r)\]
is an isomorphism. Taking objectwise isomorphisms we can form $B(N^k \sf{C})^\simeq$ and it follows from \cite[Proposition 1.4]{SegalCC} that for each $k \geq 1$ the natural map  $B(N^k \sf{C})^\simeq \to \Omega B(N^{k+1} \sf{C})^\simeq$ is an equivalence.

Note that $B(N^{k} \sf{C})^\simeq$ has a $\fr{S}_k$-symmetry given by permuting the indices, and the adjoints $S^\ell \wedge B(N^{k+\ell} \sf{C})^\simeq \to B(N^{k+\ell} \sf{C})^\simeq$ of the composition of the previous maps are $\fr{S}_k \times \fr{S}_\ell$-equivariant. Together, these assemble to a symmetric spectrum $B(\bf{N}\sf{C})^\simeq \coloneqq \{ B(N^k \sf{C})^\simeq\}_{k \geq 0}$ that agrees with Segal's $\bf{B} i\Gamma_\sf{C}$ \cite[\S 1]{SegalCC}. Its infinite loop space receives maps
\[B\sf{C}^\simeq \lra \Omega B(N^1 \sf{C})^\simeq \overset{\simeq}\lra \Omega^2 B(N^2 \sf{C})^\simeq \overset{\simeq}\lra \cdots \overset{\simeq}\lra \Omega^\infty B(\bf{N}\sf{C})^\simeq.\]
The domain is an $E^\rm{u}_\infty$-space since sums make the groupoid core $\sf{C}^\simeq$ into a symmetric monoidal category, the target is an $E_\infty$-space by concatenation of loops, and the map can be lifted to one of $E^\rm{u}_\infty$-spaces that exhibits $\Omega^\infty B(\bf{N} \sf{C})^\simeq$ as the group completion of $B\sf{C}^\simeq$ \cite[Proposition 4.1]{SegalCC}.

\medskip

\subsubsection{A filtered $N_\bullet$-construction} Given a rank function, we can endow the above constructions with a rank filtration: we let $\rm{fil}^\rm{rank}_r B(N^k \sf{C})^\simeq$ be the geometric realisation of the full $k$-fold simplicial subcategory on those functors whose values are objects of $\sf{C}$ of rank $\leq r$. This is compatible with the structure of the symmetric spectrum, lifting $B(\bf{N}\sf{C})^\simeq$ to a filtered spectrum $\rm{fil}^\rm{rank}B(\bf{N}\sf{C})^\simeq$.

\subsection{Iterated bar construction} We next recall iterated bar construction model, as used in \cite{GKRW18} (see also \cite{BasterraMandell,Fresse}).

\subsubsection{The iterated bar construction is the $N_\bullet$-construction}
The groupoid core $\sf{C}^\simeq$ is a symmetric monoidal groupoid and the rank function induces a symmetric monoidal functor to $\bb{N}$ with symmetric monoidal structure given by addition. Taking classifying spaces we get a map of $E^\rm{u}_\infty$-algebras $\bf{BC}^\simeq \to \bb{N}$ in the category $\Spc$ of spaces which lifts to a unique map 
\[\bf{BC}^\simeq \lra \bf{N}\] 
of $E_\infty^\rm{u}$-algebras in $\Fun(\bb{N},\Spc)$. Applying $\iota_!^\alg$ to this yields a map $\iota_!^\alg(\bf{BC}^\simeq) \to \iota_!^\alg(\bf{N})$ of filtered $E_\infty^\rm{u}$-algebras, which can be described explicitly: $\iota_!^\alg(\bf{N})$ is the unique filtered $E_\infty^\rm{u}$-algebra given in filtration degree $n$ by $\{0,1,\ldots,n\}$ and multiplication given by addition, and $\iota_!^\alg(\bf{BC}^\simeq)$ is obtained by pulling back this filtration:
\[\iota_!^\alg(\bf{BC}^\simeq) \simeq \bf{BC}^\simeq \times_{\bf{N}} \iota_!^\alg(\bf{N}).\]
The composition of this with $\iota_!^\alg(\bf{N}) \to 1$ is the filtered group completion augmentation $\epsilon^\fil_\gc$. The rank spectral sequence in \cite[Proposition 13.29, Remark 13.30]{GKRW18} then arises from the induced filtration on the iterated bar spectrum $\{B^{E_k}(\bf{BC}^\simeq,\epsilon_\gc)\}_{k \geq 0}$ defined as in \cite[Section 13.8]{GKRW18} in terms of the iterated bar constructions.

It is easiest to construct the iterated bar construction with respect to the group completion augmentation when modelling $E_\infty^\rm{u}$-algebras in $\Spc$ as \emph{special $\Gamma$-spaces} \cite{MayThomason} \cite[2.4.2.5]{LurieHA}: these are functors
\[F \colon \Fin_* \lra \Spc\]
satisfying the Segal property \cite[\S 1]{SegalCC}. For the $E_\infty^\rm{u}$-algebra $\bf{BC}^\simeq$, a special $\Gamma$-space model is given by taking the core of $\Gamma_\bf{C}$ \cite{MayThomason,MayPermutative} (one needs to first replace $\sf{C}$ by a permutative category and model $E_\infty^\rm{u}$ by the Barratt--Eccles operad):
\begin{align*} \bf{BC}^\simeq \colon \Fin_* &\lra \Spc \\
S_+ &\longmapsto B\Gamma_\bf{C}(S_+)^\simeq.\end{align*}
We get a $k$-fold simplicial object $B^k_{\bullet,\ldots,\bullet}( \bf{BC}^\simeq )$ as the composition
\[(\Delta^\op)^k \xrightarrow{\rm{Gap}^k} (\rm{Fin}_*)^k \overset{\wedge}\lra \Fin_* \overset{ \bf{BC}^\simeq }\lra \Spc\]
whose geometric realisation we denote $B^k(\bf{BC}^\simeq)$, naturally pointed using that $\bf{BC}^\simeq(\langle 0 \rangle) \simeq \ast$, and this is naturally equivalent to $B^{E_k}(\bf{BC}^\simeq,\epsilon_\gc)$, e.g.~because it preserves sifted colimits and on free $E_\infty^\rm{u}$-algebras agrees with $\rm{free}_{E^\rm{u}_\infty}(\Sigma^k(-)_+)$. The structure maps of the iterated bar spectrum are from this perspective given by thinking of the $k$-fold iterated bar construction as $1$-simplices in the $(k+1)$-fold iterated bar construction. Unwinding the definition, we thus see that this model of the iterated bar spectrum is isomorphic to $B(\bf{NC})^\simeq$.

\subsubsection{The filtration on the iterated bar construction} The filtration on the infinite bar construction spectrum of $\bf{BC}^\simeq \times_{\bf{N}} \iota_!^\alg(\bf{N})$ is given in filtration degree $r$ by the subobject of those simplices whose values are objects of $\bf{C}$ of rank $\leq r$ (these are evidently closed under the simplicial structure maps). Thus we see that it agrees with the rank filtration on the $N_\bullet$.

\subsection{$S_\bullet$-construction} We next recall the $S_\bullet$-construction \cite[Section 1.3]{Waldhausen}.

\subsubsection{The $S_\bullet$-construction} We fix the structure of a Waldhausen category on $\sf{C}$ with category of weak equivalences given by isomorphisms and category of cofibrations $co\sf{C}$ given by morphisms isomorphic to the inclusion $A \to A \vee B$ of a summand. Recall that $\rm{Ar}(-) \colon \sf{Cat} \to \sf{Cat}$ denotes the construction that extracts from a category its category of arrows.

\begin{definition} $S_n \sf{C}$ is given by the full subcategory of $\rm{Fun}(\rm{Ar}([n]),\sf{C})$ whose objects are functors $G \colon \rm{Ar}([n]) \to \sf{C}$ satisfying 
	\begin{enumerate}[(i)]
		\item $G(j \to j) \cong \ast$ for $0 \leq j \leq n$,
		\item  in each square
	\[\begin{tikzcd} G(i \to j) \rar \dar & G(i \to k) \dar \\[-5pt]
		G(j \to j) \rar & G(j \to k) \end{tikzcd} \qquad \text{for $0 \leq i\leq j \leq k \leq n$,}\]
	the top map is a cofibration and the square is a pushout. 
\end{enumerate} It is natural in $[n]$ through precomposition with the induced map on arrow categories, which preserves conditions (i) and (ii), yielding a functor $S_\bullet \sf{C} \colon \Delta^\rm{op} \to \sf{Cat}$.
\end{definition}

We can restrict to the wide subcategory $(S_\bullet \sf{C})^\simeq$ with same objects but restricting to natural transformations whose components are isomorphisms. Since $\sf{C}^\simeq$ and $(S_1 \sf{C})^\simeq$ are equivalent, there is a map
\[B\sf{C}^\simeq \lra \Omega B(S_\bullet \sf{C})^\simeq.\]
The $S_\bullet$-construction may be iterated as in \cite[Section 1.3]{Waldhausen}. The resulting $k$-fold simplicial category $S^k_\bullet$ can also be constructed in a single go as an appropriate subcategory of functors $\rm{Ar}([n_1]) \times \cdots \times \rm{Ar}([n_k]) \to \sf{C}$. Taking objectwise natural isomorphisms we can form $B(S^k \sf{C})^\simeq$ and it follows from \cite[p.~342]{Waldhausen} that for $k \geq 1$ the natural map $B(S^k \sf{C})^\simeq \to \Omega B(S^{k+1} \sf{C})^\simeq$ is an equivalence.

Note that $B(S^k \sf{C})^\simeq$ has an $\fr{S}_k$-symmetry given by permuting the indices, and the adjoints $\Sigma^\ell B(S^k \sf{C})^\simeq \lra B(S^{k+\ell} \sf{C})^\simeq$ of iterations of the previous maps are $\fr{S}_{k} \times \fr{S}_{\ell}$-equivariant. These assemble to a symmetric spectrum $B(\bf{S}\sf{C})^\simeq = \{B(S^k\sf{C})^\simeq\}_{k \geq 0}$, whose infinite loop space receives a map of $E_\infty^\rm{u}$-algebras
\[B\sf{C}^\simeq \lra \Omega B(S \sf{C})^\simeq \overset{\simeq}\lra  \Omega^2 B(S^2 \sf{C})^\simeq \overset{\simeq}\lra \cdots \overset{\simeq}\lra \Omega^\infty B(\bf{S}\sf{C})^\simeq.\]

\subsubsection{A filtered $S_\bullet$-construction} Suppose now once more that $\sf{C}$ comes with a notion of rank compatible with sum, then we can add a rank filtration to the above construction: we let $\rm{fil}^\rm{rank}_r B(S^k \sf{C})^\simeq$ be the geometric realisation of the full $k$-fold simplicial subcategory on those functors whose values are objects of $\sf{C}$ of rank $\leq r$. This is compatible with the structure of a symmetric spectrum, lifting $B(\bf{S} \sf{C})^\simeq$ to a filtered spectrum $\rm{fil}^\rm{rank}B(\bf{S} \sf{C})^\simeq$.

\subsection{Comparison of $N_\bullet$- and $S_\bullet$-construction} 

\subsubsection{Comparison as spectra}
In \cite[Section 1.8]{Waldhausen}, Waldhausen constructs a functor of simplicial categories $\rho \colon N_\bullet \sf{C} \to S_\bullet \sf{C}$, see also \cite[p.~126]{DGM}. This sends a functor $F \colon \rm{Sub}(\langle n \rangle) \to \sf{C}$ in $N_n \sf{C}$ to the functor $\rho F \colon \rm{Ar}([n]) \to \sf{C}$ defined on objects as
\[\rho F(i \to j) \coloneqq F((i,j])\]
where $(i,j] \coloneqq \{i+1,i+2,\ldots,j\}$, and on a morphism $(i \to j) \to (i' \to j')$ in $\rm{Ar}([n])$, where $i \leq i' \leq j'$ and $j \leq j'$, as the unique map
\[F((i,j]) \lra F((i,j']) \cong F((i,i']) \vee F((i',j']) \lra F((i',j'])\]
where left map is induced by the inclusion $(i,j] \subseteq (i,j']$, the middle isomorphism is induced by $F$, and the right map is zero on the first term.

This construction may be iterated as follows: the $N_p \sf{C}$ and $S_p \sf{C}$ are again categories with sums so we have a map of $k$-fold simplicial categories
\[N^k \sf{C} \lra N^{k-1} S^1 \sf{C} \lra N^{k-2}S^2 \sf{C} \lra \cdots \lra S^k \sf{C}.\]
To construct this directly, think of the domain as functors $\rm{Sub}(\langle n_1 \rangle \wedge \cdots \wedge \langle n_k \rangle) \to \sf{C}$ and the target as functors $\rm{Ar}([n_1]) \times \cdots \times \rm{Ar}([n_k]) \to \sf{C}$. Doing so, we see that we get $\fr{S}_k$-equivariant maps 
\[B(N^k \sf{C})^\simeq \lra B(S^k \sf{C})^\simeq\]
compatible with the structure maps of the symmetric spectra, yielding the map of spectra that is the subject of \cite[Theorem 1.8.1]{Waldhausen}: in it, a cofibration $A \to B \in \rm{Ar}(\sf{C})$ is said to be \emph{splittable} if it is isomorphic under $A$ to the summand inclusion $A \to A \vee (B \cup_A *)$.

\begin{theorem}If every cofibration is splittable, then the map $B(\bf{N}\sf{C})^\simeq \to B(\bf{S} \sf{C})^\simeq$ is an equivalence of spectra.\end{theorem}

\subsubsection{Comparison as filtered spectra}
We would like to extend this in the presence of rank filtration. Note that given a rank function on $\sf{C}$ it is clear from the construction that the map $B(\bf{N}\sf{C})^\simeq \to B(\bf{S}\sf{C})^\simeq$ lifts to one of filtered spectra. However, this only seems to be an equivalence of filtered spectra under quite stringent conditions:

\begin{definition}Let $\sf{C}$ be a category with sums. We say it \emph{has the Nesterenko--Suslin property} if for objects $A,B$ the natural map
	\[\rm{Aut}_\sf{C}(A) \times \rm{Aut}_\sf{C}(B) \lra \rm{Aut}_{\rm{Ar}(\sf{C})}(A \to A \vee B)\]
induces an isomorphism on homology.\end{definition}

\begin{proposition}If $\sf{C}$ is a category with sums with the Nesterenko--Suslin property and so that every cofibration is splittable, then
	\[\rm{fil}^\rm{rank} B(\bf{N}\sf{C})^\simeq \lra \rm{fil}^\rm{rank} B(\bf{S} \sf{C})^\simeq\]
is an equivalence of filtered spectra.
\end{proposition}

\begin{proof}Since the spectra that appear as filtrations are visibly connective, it suffices to prove that the map is a homology equivalence. The map $\rho$ induces a surjection on isomorphism classes of objects $\pi_0(N^k_{p_1,\ldots,p_n}(\sf{C})^\simeq) \to \pi_0(S^k_{p_1,\ldots,p_n}(\sf{C})^\simeq)$ since every object is splittable. It then is enough to prove that the map on stabilisers of objects is a homology equivalence, but arguing as in \cite[Proposition 5.13]{GKRW20} this follows from Nesterenko--Suslin property by an induction over a partial order encoding how a splitting assembles to a ``flag'' as in the iterated $S_\bullet$-construction.
\end{proof}

\subsection{$U_\bullet$-construction and comparison} For completeness, we outline the comparison of this to  Campbell--Zakharevich's $U_\bullet$-construction. If $\sf{C}$ has finite sums that are disjoint in the sense that the pullback $A \times_{A \vee B} B$ exists and is initial, then $\sf{C}$  admits the structure of a \emph{convenient addition category} \cite[Definition 2.1]{CKZ}. For this, there is a $U_\bullet$-construction \cite[Definition 2.7]{CKZ} defined like the $N_\bullet$-construction, but $F$ only having values on subsets of the form $(i,j]$. These may be iterated, yielding a symmetric spectrum $\bf{U}\sf{C} \coloneqq \{B(U^k\sf{C})^\simeq\}_{k \geq 0}$ and maps
\[B\sf{C}^\simeq \lra \Omega B(U\sf{C})^\simeq \overset{\simeq}\lra \Omega^2 B(U^2\sf{C})^\simeq \overset{\simeq}\lra \cdots \overset{\simeq}\lra \Omega^\infty B(\bf{U}\sf{C})^\simeq.\]
There are evident forgetful maps $N_\bullet \sf{C} \to U_\bullet \sf{C}$ and they induce, upon iterating, restricting to isomorphisms, and geometric realisation, a map of symmetric spectra $B(\bf{N}\sf{C})^\simeq \to B(\bf{U}\sf{C})^\simeq$. This is an equivalence because each functor $N_n\sf{C}^\simeq \to U_n\sf{C}^\simeq$ is already an equivalence of categories; see also \cite[Proposition 2.19]{CKZ} comparing the $U_\bullet$-construction to Segal's $\Gamma$-space construction. Using a rank function compatible with sums to induce a $\bb{Z}_{\leq}$-valuation on $\sf{C}$, lifting $B(\bf{U}\sf{C})^\simeq$ to a filtered spectrum $\rm{fil}^\rm{rank})(\bf{U}\sf{C})^\simeq$ and the above equivalence to an equivalence of filtered spectra
\[\rm{fil}^\rm{rank}B(\bf{N}\sf{C})^\simeq \lra \rm{fil}^\rm{rank}B(\bf{U}\sf{C})^\simeq.\]

\bibliographystyle{amsalpha}
\bibliography{./refs}

\bigskip

\end{document}